\documentclass[12pt,a4paper]{article}
\usepackage[T1]{fontenc}
\usepackage[utf8]{inputenc}
\usepackage[british]{babel}
\usepackage{amsmath,amssymb,amsthm}
\usepackage{tensor}
\usepackage{xcolor}
\usepackage[all]{xy}
\usepackage[noadjust]{cite}
\numberwithin{equation}{section}
\usepackage{tikz}
\usetikzlibrary{knots}

\usepackage[shortlabels]{enumitem}
\setlist[enumerate]{leftmargin=*}
\setlist[itemize]{leftmargin=*}
\usepackage[hidelinks,hypertexnames=false]{hyperref}

\let\conj=\induced

\newcommand{\Z}{\mathbb{Z}}

\DeclareMathOperator{\Soc}{Soc}

\DeclareMathOperator{\Aut}{Aut}

\DeclareMathOperator{\id}{id}

\DeclareMathOperator{\GL}{GL}

\newtheorem{teo}{Theorem}[section]
\newtheorem{prop}[teo]{Proposition}

\newtheorem{athm}{Theorem}

\theoremstyle{definition}

\theoremstyle{remark}
\newtheorem{remark}[teo]{Remark}

\theoremstyle{definition}
\newtheorem{ex}[teo]{Example}

\newtheorem{lemma}[teo]{Lemma}

\title{Classification of skew braces whose additive group is free abelian of rank two}
\date{}
\author{Adolfo Ballester-Bolinches\thanks{Departament de Matem\`atiques, Universitat de Val\`encia, Avda.\ Vicent Andr\'es Estell\'es, 19, 46100 Burjassot, Val\`encia, Spain, \texttt{Adolfo.Ballester@uv.es}, \texttt{Ramon.Esteban@uv.es},  \texttt{Pedro.A.Perez@uv.es}, ORCID: 0000-0002-2051-9075, 0000-0002-2321-8139, 0009-0009-7082-9002} \and Ram\'on Esteban-Romero\addtocounter{footnote}{-1}\footnotemark \and Leonid A. Kurdachenko\thanks{Department of Algebra and Geometry, Oles Honchar Dnipro National University,
Dnipro 49010, Ukraine, \texttt{lkurdachenko@gmail.com}, ORCID: 0000-0002-6368-7319}\ \thanks{Part of the research of this author has been carried out in the Departament de Matemàtiques, Universitat
de València, Avda.\ Vicent Andr\'es Estell\'es, 19, 46100 Burjassot, València, Spain.}  \and Pedro P\'erez-Altarriba\addtocounter{footnote}{-3}\footnotemark}
\begin{document}
\maketitle
\begin{abstract}
  We classify, up to isomorphism, the skew braces whose additive group is free abelian of rank two and whose socle has finite index. We prove that there are exactly $16$ such braces and give an explicit multiplication law for each of them. Our approach is based on the finite subgroups of $\operatorname{GL}_2(\mathbb{Z})$, together with congruence and conjugacy arguments adapted to the socle lattice. It provides a direct rank-two alternative to the general cohomological and computational enumeration of cofinite integral braces. We also identify the multiplicative group of each brace, obtaining twelve of the seventeen wallpaper groups:
  \[\text{$\mathsf{p1}$, $\mathsf{p2}$, $\mathsf{pm}$, $\mathsf{pg}$, $\mathsf{cm}$, $\mathsf{p3}$, $\mathsf{p4}$, $\mathsf{pmm}$, $\mathsf{pmg}$, $\mathsf{pgg}$, $\mathsf{cmm}$, and $\mathsf{p4g}$.}\]



\end{abstract}
\section{Introduction}

The Yang–Baxter equation (YBE) first appeared independently in 1967 and 1972 in the works of Yang \cite{Yang67} and Baxter \cite{Baxter72}, respectively. Over the years, the equation has gained relevance as it has appeared in several fields of mathematics and physics. Hence, the study of the solutions of the YBE is a problem of significant interest. In 1992, Drinfel'd proposed the study of the so-called \emph{set-theoretic solutions of the YBE}. They are tuples $(X,r)$ where $X$ is a set and $r\colon X\times X\rightarrow X\times X$ is a map satisfying
\[(r\times \id_X)(\id_X\times r)(r\times \id_X)=(\id_X\times r)(r\times \id_X)(\id_X\times r).\]
We will denote a solution as $r(x,y)=(\lambda_x(y),\rho_y(x))$ for all $x,y\in X$. A solution is \emph{non-degenerate} if $\lambda_x$ and $\rho_y$ are bijections for all $x,y\in X$ and it is \emph{involutive} if $r^2=\id_X$. From now on a \emph{solution} will be a non-degenerate, set-theoretic solution of the YBE.

Several algebraic structures were introduced to study this type of solutions. Skew braces were introduced by Guarnieri and Vendramin in 2017 (see \cite{GuarnieriVendramin17}) as a generalisation of braces, defined by Rump in 2007 (see \cite{Rump07}). A skew \emph{(left) brace} is a set $B$ endowed with two group operations $(B,+)$, called the \emph{additive group} and $(B,\cdot)$, called the \emph{multiplicative group}, satisfying the distributivity property
\[a(b+c)=ab-a+ac\text{ for all }a,b,c\in B.\]
We say that $B$ is a brace if $(B,+)$ is abelian.

We have that $(B,\cdot)$ acts via automorphism on $(B,+)$ by the so-called \emph{lambda map}
\[\lambda\colon (B,{\cdot})\longrightarrow \Aut(B,+),\quad \lambda_a(b)=-a+ab\text{ for all }a,b\in B.\]

A \emph{subbrace} is a subset that is a subgroup of both $(B,+)$ and $(B,\cdot)$. Furthermore, a subbrace is an \emph{ideal} if it is lambda-invariant and normal in $(B,+)$ and $(B,{\cdot})$. Ideals are relevant since we can make quotients with them. An important ideal for this work is the \emph{socle}, that is just $\Soc(B)=\ker\lambda\cap Z(B,+)$. Following Rump \cite{Rump19-tams-cyclic2}, we will say that a brace has \emph{finite index} if $B/\Soc(B)$ is finite.

For an involutive solution $(X,r)$, Etingof, Schedler, and Soloviev defined in \cite{EtingofSchedlerSoloviev99} a group, called the \emph{structure group} of the solution.
\[G(X,r)=\langle X\;|\; \{xy=\lambda_x(y)\rho_y(x),\quad x,y\in X\}\rangle.\]

After that, in 2007, Rump \cite{Rump07} defined a second operation $+$ over $G(X,r)$ such that $(G(X,r),+)\cong \Z^{|X|}$ and $(G(X,r),+,\cdot)$ is a brace, the \emph{structure brace} of the solution. Moreover, 
\[(G(X,r)/\Soc(G(X,r)),\cdot)\cong \langle\lambda_x\;|\;x\in X\rangle\le %
  \Sigma_X.\]

Hence, when $(X,r)$ is a finite involutive solution, we have that the structure brace has a free abelian additive group of finite rank and finite index. Therefore, the study of this type of braces is of great importance in order to comprehend the solutions of the YBE.

The skew braces with free abelian additive group of rank $1$ appear as a consequence of \cite[Appendix, Example~A.2]{EtingofSchedlerSoloviev99}.
\begin{teo}
Up to isomorphism, the braces $B$ such that $(B,+)=\Z$ are the following:
\begin{enumerate}
\item $x\cdot y=x+y$ for all $x,y\in B$.
\item $x\cdot y=x+(-1)^xy$ for all $x,y\in B$.
\end{enumerate}
\end{teo}

In \cite[Proposition~4]{Rump24-jalg}, Rump proved that the multiplicative group of a brace with free abelian additive group of rank $n$ and finite index, called there a \emph{cofinite integral brace}, is a crystallographic group of dimension $n$. Moreover, in \cite[Section~5 and 6]{Rump24-jalg}, he found all the possible crystallographic groups of dimension $2$ that can appear as a multiplicative group in this context.
\begin{teo}
The two-dimensional crystallographic groups that occur as multiplicative groups of skew braces whose additive group is free abelian of rank two and whose socle has finite index are
\[\text{$\mathsf{p1}$, $\mathsf{p2}$, $\mathsf{pm}$, $\mathsf{pg}$, $\mathsf{cm}$, $\mathsf{p3}$, $\mathsf{p4}$, $\mathsf{pmm}$, $\mathsf{pmg}$, $\mathsf{pgg}$, $\mathsf{cmm}$, and $\mathsf{p4g}$.}\]
\end{teo}

A subsequent partial classification in rank two was obtained by Nasybullov and Novikov \cite[Theorem~A]{NasybullovNovikov25}. %
More recently, Lutowski, Szczepa\'nski, and Zamojska-Dzienio \cite{LutowskiSzczepanskiZamojskaDzienio26-arXiv-cofin-int-braces-crystallographic-gps} developed a general framework for enumerating cofinite integral braces. Their approach describes brace structures on crystallographic groups in terms of bijective $1$-cocycles and finite group actions, and implements this description through computer-assisted searches in the \textsf{CARAT} database \cite{OpgenorthPleskenSchulz08-CARAT} for \textsf{GAP} \cite{GAP4-16-1}. In particular, their enumeration yields $16$ isomorphism classes in rank two.

In the present paper, we give an independent and explicit classification in rank two. Our approach is tailored to the low-dimensional setting and proceeds directly from the finite subgroups of $\GL_2(\mathbb{Z})$. We first determine the possible images of the lambda map and then analyse, by elementary matrix and group-theoretic arguments, the brace structures associated with each possibility. This yields multiplication laws for all $16$ braces and proves directly that they are pairwise non-isomorphic and that they exhaust all possibilities.

Thus, although our classification agrees with the computational census in \cite{LutowskiSzczepanskiZamojskaDzienio26-arXiv-cofin-int-braces-crystallographic-gps}, its purpose and method are different. The general cohomological and computational machinery of \cite{LutowskiSzczepanskiZamojskaDzienio26-arXiv-cofin-int-braces-crystallographic-gps} is designed to work uniformly in higher dimensions; in rank two, however, the problem admits a substantially more direct treatment. Our method avoids a search through the database of two-dimensional crystallographic groups and makes transparent how the $16$ braces arise from the arithmetic and conjugacy theory of finite subgroups of $\operatorname{GL}_2(\mathbb{Z})$.
More precisely, our contribution is threefold:
\begin{enumerate}
  \item we derive all cofinite brace structures on $\mathbb{Z}^2$ directly from the finite subgroups of $\operatorname{GL}_2(\mathbb{Z})$;
\item we provide explicit multiplication laws for representatives of all $16$ isomorphism classes; and
\item we identify the multiplicative group of each brace by determining its translation lattice, the integral conjugacy class of its point group, and the occurrence of reflections and glide reflections.
  \end{enumerate}

  A preliminary version of our results was presented at the \emph{XXII Non-Associative Day in Madrid} on 5 June 2026%
  . We are grateful to Antonio Viruel for a comment following that presentation, which prompted us to include the explicit identification of the multiplicative groups of the sixteen braces as wallpaper groups.
  
Note that if $g$ is an element of a group of finite order dividing~$t$ and $k+t\Z=r+t\Z$ for $k$, $t\in\Z$, then we have that $g^k=g^r$. This allows us to write $g^{k+t\Z}=g^k$. This convention will be used throughout the paper. Our main theorem gives both the exact number of isomorphism classes and explicit representatives.

\begin{athm}\label{teo-A}
Up to isomorphism, there are $16$ skew left braces whose additive group is a free abelian group of rank two and for which $B/{\operatorname{Soc}(B)}$ is finite. They are as follows:

\begin{itemize}

\item $B=\Soc(B)$.

\begin{enumerate}[1.]
\setcounter{enumi}{0}

\item Trivial skew brace associated with $\Z\oplus \Z$.

\end{enumerate}
\item $B/\Soc(B)$ is the trivial skew brace associated with $C_2$.
\begin{enumerate}[1.]
\setcounter{enumi}{1}
\item  
\[(x_1,x_2)\cdot (y_1,y_2)=(x_1,x_2) + (-1)^{x_1}(y_1,y_2).\]

\item
\[(x_1,x_2)\cdot (y_1,y_2)= (x_1,x_2)+(y_1,(-1)^{x_1}y_2).\]

\item 
\[(x_1,x_2)\cdot (y_1,y_2)= (x_1,x_2)+((-1)^{x_1}y_1,y_2).\]

\item 
  \[(x_1,x_2)\cdot (y_1,y_2)=
    \begin{cases}
      (x_1,x_2)+(y_1,y_2) & \text{if }x_1\text{ is even},\\
      (x_1,x_2)+(y_1+2y_2,-y_2)& \text{if }x_1\text{ is odd}.
    \end{cases}
  \]

\item 
  \[(x_1,x_2)\cdot (y_1,y_2)=
    \begin{cases}
      (x_1,x_2)+(y_1,y_2) & \text{if }x_1\text{ is even},\\
      (x_1,x_2)+(y_1,y_1-y_2)& \text{if }x_1\text{ is odd}.
    \end{cases}%
  \]

\end{enumerate}

\item $B/\Soc(B)$ is the trivial skew brace associated with $C_3$.

\begin{enumerate}[1.]
\setcounter{enumi}{6}

\item
  \begin{align*}
    (x_1,x_2)&\cdot (y_1,y_2)\\&=\begin{cases}
(x_1,x_2)+(y_1,y_2) & \text{if }x_1\equiv 0\pmod{3},\\
(x_1,x_2)+(y_1-3y_2,y_1-2y_2)& \text{if }x_1\equiv 1\pmod{3},\\
(x_1,x_2)-(2y_1-3y_2,y_1-y_2)& \text{if }x_1\equiv 2\pmod{3}.\end{cases}
  \end{align*}

\end{enumerate}

\item $B/\Soc(B)$ is the unique non-trivial skew brace with multiplicative group $C_4$.

\begin{enumerate}[1.]
\setcounter{enumi}{7}

\item 
  \[(x_1,x_2)\cdot (y_1,y_2)=
    \begin{cases}
      (x_1,x_2)+(-1)^{x_2}(y_1,y_2) & \text{if }x_1\text{ is even},\\
      (x_1,x_2)+(-1)^{x_2}(y_1-2y_2,y_1-y_2)& \text{if }x_1\text{ is odd}.\\
    \end{cases}
  \]

\end{enumerate}

\item $B/\Soc(B)$ is the trivial skew brace associated with $C_2\times C_2$.

\begin{enumerate}[1.]
\setcounter{enumi}{8}

\item
\[(x_1,x_2)\cdot (y_1,y_2)= (x_1,x_2)+(-1)^{x_1}(y_1,(-1)^{x_2}y_2).\]

\item 
\[(x_1,x_2)\cdot (y_1,y_2)= (x_1,x_2)+(-1)^{x_1}((-1)^{x_2}y_1,y_2).\]

\item
\[(x_1,x_2)\cdot (y_1,y_2)=\begin{cases}
(x_1,x_2)+(-1)^{x_1}(y_1,y_2) & \text{if }x_2\text{ is even},\\
(x_1,x_2)+(-1)^{x_1}(y_1,-2y_1-y_2)& \text{if }x_2\text{ is odd}.
\end{cases}
\]

\item
  \[(x_1,x_2)\cdot (y_1,y_2)=
    \begin{cases}
(x_1,x_2)+(-1)^{x_1}(y_1,y_2) & \text{if }x_2\text{ is even},\\
(x_1,x_2)+(-1)^{x_1}(-y_1,2y_1+y_2)& \text{if }x_2\text{ is odd}.
\end{cases}
\]

\end{enumerate}

\item $B/\Soc(B)$ is the unique non-trivial skew brace with multiplicative group $C_2\times C_2$.

\begin{enumerate}[1.]
\setcounter{enumi}{12}

\item
\[(x_1,x_2)\cdot (y_1,y_2)=\begin{cases}
(x_1,x_2)+(-1)^{x_1}(y_1,y_2) & \text{if }\frac{x_1(x_1-1)}{2}\text{ is even},\\
(x_1,x_2)+(-1)^{x_1}(y_1,-y_2) & \text{if }\frac{x_1(x_1-1)}{2}\text{ is odd}.
\end{cases}
\]

\item  \begin{align*}
         (x_1,x_2)&\cdot (y_1,y_2)\\&=\begin{cases}
(x_1,x_2)+(-1)^{x_1}(y_1,y_2) & \text{if }\frac{x_1(x_1-1)}{2}\text{ is even},\\
(x_1,x_2)+(-1)^{x_1}(y_1+4y_2,-y_2) & \text{if }\frac{x_1(x_1-1)}{2}\text{ is odd}.
\end{cases}\end{align*}

\item \[(x_1,x_2)\cdot (y_1,y_2)=\begin{cases}
(x_1,x_2)+(-1)^{x_1}(y_1,y_2) & \text{if }\frac{x_1(x_1-1)}{2}\text{ is even},\\
(x_1,x_2)+(-1)^{x_1}(y_1,y_1-y_2) & \text{if }\frac{x_1(x_1-1)}{2}\text{ is odd}.
\end{cases}\]

\end{enumerate}

\item $B/\Soc(B)$ has non-abelian multiplicative group.
\begin{enumerate}[1.]
\setcounter{enumi}{15}
\item 
\[x\cdot y = x+ A^{m_1(x)}C^{m_2(x)}y,\]
where
{\footnotesize \[A=\begin{bmatrix}
1 & -2 \\ 1 & -1
\end{bmatrix},\quad C = \begin{bmatrix}
-1 & 0 \\ -1 & 1
\end{bmatrix}\]}
and $m_1\colon B\rightarrow \Z_4$, $m_2\colon B\rightarrow \Z_2$ given by
\[m_1(x_1,x_2)=(-1)^{x_2}x_1+4\mathbb{Z},\quad m_2(x_1,x_2)=\frac{(x_1-1)(x_1-2x_2)}{2}+2\mathbb{Z}.\]
Here $B/\Soc(B)$ is the unique skew brace with additive group $C_4\times C_2$, multiplicative group dihedral of order~$8$ and socle of order~$1$.%
\end{enumerate}

\end{itemize}
\end{athm}
The proof is organised as follows. In Section~\ref{sec-2}, we recall the finite subgroups of $\operatorname{GL}_2(\mathbb{Z})$ and refine their conjugacy classification under the congruence restrictions imposed by the brace structure. Section~\ref{sec-abel} treats the cases in which the multiplicative group of $B/{\operatorname{Soc}(B)}$ is abelian, separating the cyclic and elementary abelian cases. Section~\ref{sec-dih} deals with the non-abelian case and shows that exactly one further brace occurs. Finally, in Section~\ref{sec-mult-grps} we identify the multiplicative group of each of the $16$ braces as one of the twelve wallpaper groups allowed by Rump's theorem. The latter identification is carried out directly from the socle lattice, the point-group action and the distinction between reflections and glide reflections.

We emphasise that our use of computation is limited to extracting,  with the \textsf{YangBaxter} package \cite{VendraminKonovalov25-YangBaxter-0.10.7} for \textsf{GAP} \cite{GAP4-16-1}, the finite list of possible brace structures for the non-abelian quotient $B/{\operatorname{Soc}(B)}$. The classification of their infinite lifts, the proof of uniqueness, and the identification of the associated crystallographic groups are carried out by explicit arguments.

\section{Torsion of the automorphism group}\label{sec-2}
\begin{prop}
  The automorphism group $\Aut(\Z\oplus\Z)$ of $\Z\oplus\Z$ is isomorphic to the group $\GL_2(\Z)$ of all $2\times 2$ invertible matrices with integer entries and determinant $\pm 1$.
\end{prop}

\begin{prop}[{\cite[Chapter~IX, Section~14.]{Newman1972}}]\label{prop-finite-subgrps-gl2Z}
The finite subgroups of $\GL_2(\Z)$ are isomorphic to one of the following abstract groups:
\[1,\quad C_2,\quad C_3,\quad C_4,\quad C_6,\quad C_2\times C_2,\quad D_6,\quad D_8,\quad D_{12}.\]
\end{prop}

\begin{prop}\label{prop-finite-elm-gl2Z}
Let $A$ be an element of $\GL_2(\Z)$ with finite order. Then:
\begin{enumerate}
\item If the order of $A$ is $2$, then $A$ is of the form either
 \[\begin{bmatrix}
-1 & 0 \\ 0 & -1
\end{bmatrix}\text{ or } \begin{bmatrix}
k & s \\ p & -k
\end{bmatrix}\]
with $k^2+ps=1$.\label{prop-finite-elm-gl2Z-1}
\item If the order of $A$ is $3$, then $A$ is of the form
\[\begin{bmatrix}
n & u \\ v & -(1+n)
\end{bmatrix}\]
with $n^2+n+uv=-1$.\label{prop-finite-elm-gl2Z-2}
\item If the order of $A$ is $4$, then $A$ is of the form
\[\begin{bmatrix}
k & s \\ p & -k
\end{bmatrix}\]
with $k^2+ps=-1$.\label{prop-finite-elm-gl2Z-3}
\item If the order of $A$ is $6$, then $A$ is of the form
\[\begin{bmatrix}
n & u \\ v & 1-n
\end{bmatrix}\]
with $n^2-n+uv=-1$.\label{prop-finite-elm-gl2Z-4}
\end{enumerate}
\end{prop}
\begin{proof}
Statements~\ref{prop-finite-elm-gl2Z-1} and~\ref{prop-finite-elm-gl2Z-2} are proved in \cite[Lemma~4]{KurdachenkoPylaev1983}.

\begin{enumerate}
  \setcounter{enumi}{2}
  
\item Suppose that $A$ has order~$4$, then it also has order~$4$ regarded as a matrix of $\GL_2(\mathbb{Q})$. Since $A^4=1$, the minimal polynomial of $A$ divides $x^4-1={(x-1)}{(x+1)}{(x^2+1)}$. As $A$ has order exactly~$4$, its minimal polynomial is $x^2+1$, which implies that $A$ has trace $0$ and determinant~$1$. If
  \[A=
    \begin{bmatrix}
      k&s\\
      p&t
    \end{bmatrix},\]
  then $t=-k$ and $-k^2-sp=1$, that is, $k^2+sp=-1$ and the matrix has the desired form. It is clear that every such matrix has order~$4$.

\item Suppose that $A$ has order~$6$, then it also has order~$6$ regarded as a matrix of $\GL_2(\mathbb{Q})$. Since $A^6=I$, the minimal polynomial of $A$ divides $x^6-1$. As $A$ has order exactly~$6$ and degree at most~$2$, its minimal polynomial must be the sixth cyclotomic polynomial $x^2-x+1$. Consequently, the characteristic polynomial of~$A$ must be $x^2-x+1$ and so its trace must be $1$ and its determinant must be $1$. Consequently,
  \[A=
    \begin{bmatrix}
      n&u\\
      v&1-n
    \end{bmatrix}\]
  with $n(1-n)-uv=1$, that is, $n^2-n+uv=-1$. It is clear that all matrices of this form have order~$6$.\qedhere

\end{enumerate}
\end{proof}

\begin{prop}\label{prop-C22-subgrps-gl2Z}
The subgroups of $\GL_2(\Z)$ isomorphic to $C_2\times C_2$ are of the form 
\[\bigg\langle \begin{bmatrix}
-1 & 0 \\ 0 & -1
\end{bmatrix},\; \begin{bmatrix}
k & s \\ p & -k
\end{bmatrix} \bigg\rangle\]
for some $k,s,p\in\Z$, $k^2+ps=1$.
\end{prop}
\begin{proof}
It is immediate that each subgroup of this form is isomorphic to $C_2\times C_2$. Now, let $H$ be a subgroup of $\GL_2(\Z)$ isomorphic to $C_2\times C_2$. Since $H$ is generated by two elements of order $2$, by Proposition~\ref{prop-finite-elm-gl2Z}, it is enough to check that $-I_2\in H$. If $-I_2\notin H$, then $\langle -I_2\rangle H$ is a subgroup of $\GL_2(\Z)$ isomorphic to $C_2\times C_2\times C_2$, which contradicts Proposition~\ref{prop-finite-subgrps-gl2Z}.\qedhere
\end{proof}

\subsection{Conjugacy classes of subgroups}

In the next result, we will stick to the notation used in the scope of wallpaper groups, like in \cite{MorandiWallpaper2003}, in which the dihedral groups of order $2m$ are represented with the subindex~$m$. Since this might clash with the traditional notation $D_{2m}$ used in abstract group theory for the dihedral group of order~$2m$, we will use bold symbols, such as $\mathbf{D}_4$, for the chosen matrix representatives of the integral conjugacy classes, reserving $D_8$ for the corresponding abstract dihedral group.

\begin{prop}[{\cite[Chapter~IX, Section~14.]{Newman1972}}]\label{prop-finite-conj-class-subgrps-gl2Z}
A full list of representatives of the conjugacy classes of finite subgroups of $\GL_2(\Z)$ is the following:
\begin{itemize}
\item Trivial group:
 \[\mathbf{C}_1=\bigg\{\begin{bmatrix}
1 & 0 \\ 0 & 1
\end{bmatrix}\bigg\}\] 
\item Cyclic group of order $2$:
 \[\mathbf{C}_2=\bigg\langle\begin{bmatrix}
-1 & 0 \\ 0 & -1
\end{bmatrix}\bigg\rangle,\quad \mathbf{D}_{1,p}=\bigg\langle\begin{bmatrix}
1 & 0 \\ 0 & -1
\end{bmatrix}\bigg\rangle,\quad \mathbf{D}_{1,c}=\bigg\langle\begin{bmatrix}
0 & 1 \\ 1 & 0
\end{bmatrix}\bigg\rangle\] 
\item Cyclic group of order $3$:
\[\mathbf{C}_3=\bigg\langle\begin{bmatrix}
0 & 1 \\ -1 & -1
\end{bmatrix}\bigg\rangle\] 
\item Cyclic group of order $4$:
\[\mathbf{C}_4=\bigg\langle\begin{bmatrix}
0 & 1 \\ -1 & 0
\end{bmatrix}\bigg\rangle\] 
\item Cyclic group of order $6$:
\[\mathbf{C}_6=\bigg\langle\begin{bmatrix}
0 & -1 \\ 1 & 1
\end{bmatrix}\bigg\rangle\] 
\item Elementary abelian group of order $4$:%
\[\mathbf{D}_{2,p}=\bigg\langle\begin{bmatrix}
1 & 0 \\ 0 & -1
\end{bmatrix},\begin{bmatrix}
-1 & 0 \\ 0 & -1
\end{bmatrix}\bigg\rangle,\quad \mathbf{D}_{2,c}=\bigg\langle\begin{bmatrix}
0 & 1 \\ 1 & 0
\end{bmatrix},\begin{bmatrix}
-1 & 0 \\ 0 & -1
\end{bmatrix}\bigg\rangle\]
\item Dihedral group of order $6$:
\[\mathbf{D}_{3,s}=\bigg\langle\begin{bmatrix}
1 & 0 \\ 0 & -1
\end{bmatrix},\begin{bmatrix}
0 & 1 \\ -1 & -1
\end{bmatrix}\bigg\rangle,\quad \mathbf{D}_{3,l}=\bigg\langle\begin{bmatrix}
0 & 1 \\ 1 & 0
\end{bmatrix},\begin{bmatrix}
0 & 1 \\ -1 & -1
\end{bmatrix}\bigg\rangle\]
\item Dihedral group of order $8$:
\[\mathbf{D}_4=\bigg\langle\begin{bmatrix}
0 & 1 \\ 1 & 0
\end{bmatrix},\quad\begin{bmatrix}
0 & 1 \\ -1 & 0
\end{bmatrix}\bigg\rangle\]
\item Dihedral group of order $12$:
\[\mathbf{D}_6=\bigg\langle\begin{bmatrix}
0 & 1 \\ 1 & 0
\end{bmatrix},\quad\begin{bmatrix}
0 & 1 \\ -1 & 1
\end{bmatrix}\bigg\rangle\]
\end{itemize}
\end{prop}

\begin{remark}
  Observe that
  \[
    \begin{bmatrix}
      1&1\\
      0&1
    \end{bmatrix}
    \begin{bmatrix}
      0&1\\
      1&0
    \end{bmatrix}
    \begin{bmatrix}
      1&1\\
      0&1
    \end{bmatrix}^{-1}=
    \begin{bmatrix}
      1&0\\1&-1
    \end{bmatrix}
  \]
  and so we can replace in Proposition~\ref{prop-finite-conj-class-subgrps-gl2Z} the representative $\mathbf{D}_{1,c}$ by
  \[
    \biggl\langle
    \begin{bmatrix}
      1&0\\
      1&-1
    \end{bmatrix}
    \biggr\rangle.
  \]
\end{remark}
\begin{prop}\label{prop-conj-class-elm-ord-2-3-Ht}
Let $t\in\Z$ and consider
\[H_t=\{A\in \GL_2(\Z)\;|\;a_{11}\equiv 1,\;a_{12}\equiv 0\pmod{t}\}.\]
Then $H_t$ is a subgroup of $\GL_2(\Z)$. Moreover:
\begin{enumerate}
\item A complete list of representatives of all conjugacy classes in $H_2$ of elements of order $2$ is:
\[\begin{bmatrix}
-1 & 0 \\ 0 & -1
\end{bmatrix},
\quad \begin{bmatrix}
1 & 0 \\ 0 & -1
\end{bmatrix},
\quad \begin{bmatrix}
-1 & 0 \\ 0 & 1
\end{bmatrix},
\quad \begin{bmatrix}
1 & 2 \\ 0 & -1
\end{bmatrix},
\quad \begin{bmatrix}
1 & 0 \\ 1 & -1
\end{bmatrix}.\] 
\item A complete list of representatives of all conjugacy classes in $H_3$ of elements of order $3$ is:
\[\begin{bmatrix}
1 & -3 \\ 1 & -2
\end{bmatrix}.\] 
\item A complete list of representatives of all conjugacy classes in $H_4$ of elements of order $2$ is:
\[\begin{bmatrix}
1 & 0 \\ 0 & -1
\end{bmatrix},
\quad \begin{bmatrix}
1 & 0 \\ 1 & -1
\end{bmatrix},
\quad \begin{bmatrix}
1 & 4 \\ 0 & -1
\end{bmatrix}.\]
\end{enumerate}
\end{prop}
\begin{proof}
Let $A=(a_{ij})$, $B=(b_{ij})\in H_t$. Note that
\[\pm 1=\det(A)=a_{11}a_{22}-a_{12}a_{21}\equiv a_{22}\pmod{t}.\] Hence, $\det(A)a_{22}\equiv 1\pmod{t}$. Then
\begin{align*}
(AB)_{11}&=a_{11}b_{11}+a_{12}b_{21}\equiv 1\pmod{t},\\
(AB)_{12}&=a_{11}b_{12}+a_{12}b_{22}\equiv 0\pmod{t},\\
(A^{-1})_{11}&=\det(A)a_{22}\equiv 1\pmod{t},\\
(A^{-1})_{12}&=-\det(A)a_{12}\equiv 0\pmod{t}.
\end{align*}
Therefore, $AB$, $A^{-1}\in H_t$ and $H_t$ is a subgroup of $\GL_2(\Z)$.

\begin{enumerate}
\item Denote
\[M_{-1}=\begin{bmatrix}
-1 & 0 \\ 0 & -1
\end{bmatrix},\quad M_{0}=\begin{bmatrix}
1 & 0 \\ 1 & -1
\end{bmatrix},\quad M_{1}=\begin{bmatrix}
1 & 0 \\ 0 & -1
\end{bmatrix}.\]
Consider $A=(a_{ij})\in H_2$ of order $2$.  By Proposition~\ref{prop-finite-conj-class-subgrps-gl2Z}, there exists $P\in\GL_2(\Z)$ such that $PM_{i}P^{-1}=A$, $-1\leq i\leq 1$. If $i=-1$, then $A=M_{-1}$. Suppose that $i=0$.
\[P =\begin{bmatrix}
a & b \\ c & d
\end{bmatrix},\quad PM_0P^{-1}=\det(P)\begin{bmatrix}
ad + bd + bc & -(2ab + b^2) \\
2cd + d^2 & -(ad + bc + bd)
\end{bmatrix}.\]
By reducing mod $2$ the $(1,2)$-entry, we arrive at $b\equiv 0\pmod{2}$. Then $\pm 1=ad-bc\equiv ad\pmod{2}$, so $a\not\equiv 0\pmod{2}$. This means that $a\equiv 1\pmod{2}$, and $P\in H_2$. Therefore, $A$ is conjugate to $M_0$ in $H_2$. 

Suppose that $PM_1P^{-1}=A$. Since $\pm 1\equiv ad-bc\pmod{2}$, $a$ and $b$ cannot be even at the same time, so we have three possibilities for $a$, $b$: they are either both odd, or one is odd and the other one is even. If $a$ is odd and $b$ is even, then $P\in H_2$ and $A$ is conjugate to $M_1$ in $H_2$. Suppose that $a$ is even and $b$ is odd, then
\[D=\begin{bmatrix}
0 & 1 \\ 1 & 0
\end{bmatrix},\quad P'=PD=\begin{bmatrix}
b & a \\ d & c
\end{bmatrix}\in H_2,\quad 
M_1'=D^{-1}M_1D=\begin{bmatrix}
-1 & 0 \\ 0 & 1
\end{bmatrix}\]
and $P'M_1'P'^{-1}=PM_1P^{-1}=A$, therefore, $A$ is conjugate to $M_1'$ in $H_2$. If both are odd, we can work analogously by taking
\[D=\begin{bmatrix}
1 & 1 \\ 0 & 1
\end{bmatrix},\quad PD=\begin{bmatrix}
a & a+b \\ c & c+d
\end{bmatrix}\in H_2,\quad 
M_1''=D^{-1}M_1D=\begin{bmatrix}
1 & 2 \\
0 & -1
\end{bmatrix}\]

The only matrices $Q\in\GL_2(\Z)$ such that $QM_1Q^{-1}=M_1'$ have the form
\[
  \begin{bmatrix}
    0&b\\
    c&0
  \end{bmatrix},\qquad b, c\in\{-1, 1\}
\]
and so $M_1$ and $M_1'$ are not conjugate in $H_2$. The only matrices $Q\in\GL_2(\Z)$ such that $QM_1Q^{-1}=M_1''$ have the form
\[
  \begin{bmatrix}
    a&b\\
    -a&0
  \end{bmatrix},\qquad a, b\in\{-1, 1\}
\]
and so $M_1$ and $M_1'$ are not conjugate in $H_2$. The only matrices $Q\in\GL_2(\Z)$ such that $QM_1'Q^{-1}=M_1''$ have the form
\[
  \begin{bmatrix}
    a&b\\
    0&-b
  \end{bmatrix},\qquad a, b\in\{-1,1\}
\]
and so $M_1'$ and $M_1''$ are not conjugate in $H_2$.

\item Denote 
\[M=\begin{bmatrix}
1 & -3 \\ 1 & -2
\end{bmatrix}.\]
Consider $A=(a_{ij})\in H_3$ of order $3$.  By Proposition~\ref{prop-finite-conj-class-subgrps-gl2Z}, there exists $P\in\GL_2(\Z)$ such that either $PMP^{-1}=A$ or $PM^2P^{-1}=A$. If we take
 \[Q =\begin{bmatrix}
1 & 0 \\ 1 & -1
\end{bmatrix}\in H_3,\quad QMQ^{-1}=M^2.\]
Therefore, we can suppose, without loss of generality, that $PMP^{-1}=A$. Then
\begin{align*}
  P &=\begin{bmatrix}
a & b \\ c & d
\end{bmatrix},\\
  PMP^{-1}&=\det(P)\begin{bmatrix}
ad + bd + 3ac + 2bc & -(3a^2 + 3ab + b^2) \\
3c^2 + 3cd + d^2 & -(3ac + 2ad + bc + bd)
\end{bmatrix}.
\end{align*}
By reducing mod $3$ the $(1,2)$-entry, we arrive at $b\equiv 0 \pmod{3}$. Then $\pm 1=ad-bc\equiv ad \pmod{3}$, so, $a\not\equiv 0\pmod{3}$. This means that either $a\equiv 1\pmod{3}$ or $a\equiv 2\pmod{3}$. If $a\equiv 1\pmod{3}$, then $P\in H_3$. If $a\equiv2\pmod{3}$, we can consider $-P\in H_3$ and $(-P)M(-P)^{-1}=PMP^{-1}=A$. Hence, in both cases $A$ is conjugate to $M$ in $H_3$.

\item Consider $A=(a_{ij})\in H_4$ of order $2$.  By Proposition~\ref{prop-finite-conj-class-subgrps-gl2Z}, there exists $P\in\GL_2(\Z)$ such that $PM_{i}P^{-1}=A$, $0\leq i\leq 1$. Suppose that $i=0$.
 \[P =\begin{bmatrix}
a & b \\ c & d
\end{bmatrix},\quad PM_0P^{-1}=\det(P)\begin{bmatrix}
ad + bd + bc & -(2ab + b^2) \\
2cd + d^2 & -(ad + bc + bd)
\end{bmatrix}.\]
By reducing mod $4$ the $(1,2)$-entry, we obtain that $b$ is even. Then $\pm 1=ad-bc\equiv ad\pmod 2$, so $a$ cannot be even. This means that $a$ is odd. If $b\equiv 2\pmod 4$, then by reducing mod $4$ the $(1,1)$-entry, we have
\begin{align*}
  1&=(ad-bc)(ad+bd+bc)\\
   &\equiv(ad+2c)((a+2)d+2c)&&\pmod{4}\\&\equiv a(a+2)d^2+2acd+2(a+2)cd+4c^2&&\pmod{4}\\&\equiv (a^2+2a)d^2+4acd+4cd+4c^2&&\pmod{4}\\&\equiv 3d^2&&\pmod{4}.
\end{align*}
Hence, we obtain a contradiction. Consequently, $b\equiv 0\pmod 4$ and we have two possibilities. If $a\equiv 1\pmod 4$ and $b\equiv 0\pmod 4$, then $P\in H_4$ and $A$ is conjugate to $M_0$ in $H_4$. Suppose that $a\equiv 3\pmod 4$ and $b\equiv 0 \pmod 4$, then
 \[D=\begin{bmatrix}
-1 & 0 \\ -1 & 1
\end{bmatrix},\quad PD=\begin{bmatrix}
-a-b & b \\ -c-d & d
\end{bmatrix}\in H_4,\quad 
D^{-1}M_0D=M_0.\]
Hence, $A$ is conjugate to $M_0$ in $H_4$.

Now, suppose that $PM_1P^{-1}=A$.
 \[PM_1P^{-1}=\det(P)\begin{bmatrix}
ad + bc & -2ab \\
2cd & -(ad + bc)
\end{bmatrix}.\]
By reducing mod $4$ the $(1,2)$-entry, we conclude that $ab$ is even. Since
\[\det(P)(ad+bc)=\det(P)(2ad-\det(P))=-1+2\det(P)ad,\]
reducing mod $4$ the $(1,1)$-entry, we conclude that $ad$ is  odd. Therefore, $a$ is odd and $b$ is even. Hence, we have four possibilities. If $a\equiv 1\pmod 4$ and $b\equiv 0\pmod 4$, then $P\in H_4$ and $A$ is conjugate to $M_1$ in $H_4$. Suppose that $a\equiv 3 \pmod 4$ and $b\equiv 0\pmod 4$, then
 \[D=\begin{bmatrix}
-1 & 0 \\ 0 & 1
\end{bmatrix},\quad PD=\begin{bmatrix}
-a & b \\ -c & d
\end{bmatrix}\in H_4,\quad 
D^{-1}M_1D=M_1.\]
Hence, $A$ is conjugate to $M_1$ in $H_4$. If $a\equiv 1\pmod 4$ and $b\equiv 2\pmod 4$, then
 \[D=\begin{bmatrix}
1 & 2 \\ 0 & 1
\end{bmatrix},\quad PD=\begin{bmatrix}
a & 2a+b \\ c & 2c+d
\end{bmatrix}\in H_4,\quad 
M_1'=D^{-1}M_1D=\begin{bmatrix}
1 & 4 \\ 0 & -1
\end{bmatrix} .\]
Hence, $A$ is conjugate to $M_1'$ in $H_4$. If $a\equiv 3\pmod 4$ and $b\equiv 2 \pmod 4$, then
 \[D=\begin{bmatrix}
-1 & -2 \\ 0 & 1
\end{bmatrix},\quad PD=\begin{bmatrix}
-a & -2a+b \\ -c & -2c+d
\end{bmatrix}\in H_4,\quad 
D^{-1}M_1D=M_1'.\]
Hence, $A$ is conjugate to $M_1'$ in $H_4$.

Finally, note that $M_0$ on the one hand and $M_1$ and $M_1'$ on the other hand are in different conjugacy classes of $\GL_2(\Z)$, by Proposition~\ref{prop-finite-conj-class-subgrps-gl2Z}. Now, consider $Q\in H_4$ such that $QM_1Q^{-1}=M_1'$, then
 \[Q =\begin{bmatrix}
a & b \\ c & d
\end{bmatrix},\quad 0=QM_1-M_1'Q=\begin{bmatrix}
-4c & -2b-4d \\
2c & 0
\end{bmatrix}.\]
Since $1\equiv ad-bc\equiv ad\pmod 2$, we have that $d$ is odd. Therefore, $0\equiv b=-2d\equiv 2\pmod 4$. A contradiction. In conclusion, $M_0$, $M_1$ and $M_1'$ are not conjugate in $H_4$.\qedhere
\end{enumerate}
\end{proof}

In the following, matrix congruences modulo a natural number will be understood componentwise.
\begin{prop}\label{prop-conj-class-elm-ord-4-H}
Let
\begin{align*}
  H&=\ker(\GL_2(\Z)\longmapsto\GL_2(\mathbb{F}_2))\\
   &=\{A=(a_{ij})\in \GL_2(\Z) \mid A\equiv I\pmod{2}\}.
\end{align*}
Then $H$ is a subgroup of $\GL_2(\Z)$. Moreover, all matrices $A=(a_{ij})$ of order~$4$ such that $a_{11}\equiv a_{21}\equiv 1\pmod{2}$ and $a_{12}\equiv 0 \pmod 2$ are conjugate by elements of $H$.
\end{prop}
\begin{proof}
If $\varphi\colon\GL_2(\Z)\rightarrow \GL_2(\mathbb{F}_2)$ is the homomorphism given by reducing every entry mod~$2$, we have that $H=\ker\varphi$. It follows that $H$ is a subgroup of $\GL_2(\Z)$. 

Denote 
 \[M=\begin{bmatrix}
1 & -2 \\ 1 & -1
\end{bmatrix}.\]
Consider $A=(a_{ij})\in \GL_2(\Z)$ of order $4$, $a_{11}\equiv a_{21}\equiv 1\pmod{2}$ and $a_{12}\equiv 0\pmod{2}$. By Proposition~\ref{prop-finite-conj-class-subgrps-gl2Z}, there exists $P\in\GL_2(\Z)$ such that either $PMP^{-1}=A$ or $PM^3P^{-1}=A$. Observe that for
 \[Q =\begin{bmatrix}
1 & 0 \\ 1 & -1
\end{bmatrix},\quad QMQ^{-1}=M^3.\]
Therefore, we can suppose, without loss of generality, that $PMP^{-1}=A$. Then
\begin{align*}
  P &=\begin{bmatrix}
a & b \\ c & d
\end{bmatrix},\\PMP^{-1}&=\det(P)\begin{bmatrix}
ad + bd + 2ac + bc & -2a^2 - 2ab - b^2 \\
d^2 + 2cd + 2c^2 & -ad - 2ac - bc - bd
\end{bmatrix}.
\end{align*}
By reducing mod $2$ the $(1,2)$- and $(2,1)$-entries, we conclude that $b\equiv 0\pmod{2}$ and $d\equiv 1\pmod 2$. Then $\pm 1=ad-bc\equiv ad\pmod{2}$, so $a\not\equiv 0\pmod{2}$. It follows that $a\equiv 1\pmod {2}$. If $c\equiv 0\pmod 2$, then $P\in H$ and $A$ is conjugate to $M$ by an element of $H$. If $c\equiv 1\pmod 2$, consider
 \[P'=PM=\begin{bmatrix}
a + b & - 2a - b \\ c + d & - 2 c - d
\end{bmatrix}\in H,\]and $P'MP'^{-1}=PMP^{-1}=A$, therefore, $A$ is conjugate to $M$ by an element of $H$.\qedhere
\end{proof}

\begin{prop}\label{prop-conj-class-elm-ord-2-H}
Let
\begin{align*}
  H=\{A=(a_{ij})\in \GL_2(\Z)\;|\;a_{11}&\equiv a_{22} \equiv 1\pmod{2},\\
  a_{12}&\equiv a_{21}\equiv 0\pmod{2}\}.
\end{align*}
A list of representatives of all conjugacy classes in $H$ of elements of order $2$ different from $-I$ is:
 \[\begin{bmatrix}
1 & 0 \\ 0 & -1
\end{bmatrix},
\quad \begin{bmatrix}
-1 & 0 \\ 0 & 1
\end{bmatrix},
\quad \begin{bmatrix}
1 & 2 \\ 0 & -1
\end{bmatrix},
\quad \begin{bmatrix}
-1 & -2 \\ 0 & 1
\end{bmatrix},\quad
\begin{bmatrix}
1 & 0 \\ -2 & -1
\end{bmatrix},\quad \begin{bmatrix}
-1 & 0 \\ 2 & 1
\end{bmatrix}.\]
\end{prop}
\begin{proof}
Let $A\in H$ of order $2$ and different from $-I$. By Proposition~\ref{prop-finite-conj-class-subgrps-gl2Z} there exists $P\in\GL_2(\Z)$ such that $PMP^{-1}=A$ where $M$ is either
 \[\begin{bmatrix}
1 & 0 \\ 0 & -1
\end{bmatrix}\text{ or }\begin{bmatrix}
0 & 1 \\ 1 & 0
\end{bmatrix}.\]
But in the latter case
 \[P =\begin{bmatrix}
a & b \\ c & d
\end{bmatrix},\quad PMP^{-1}=\det(P)\begin{bmatrix}
ac+bd & a^2-b^2 \\ c^2+d^2 & ac-bd
\end{bmatrix}.\]
Hence, $a\equiv b\pmod{2}$ and $c\equiv d\pmod{2}$. Therefore, $1\equiv ac+bd\equiv 0\pmod{2}$. Therefore, $M$ is the former. 

Now consider $Q$ the matrix obtained by reducing $P$ mod $2$ and taking the inverse. Then $PQ\in H$ and $A=(PQ)(Q^{-1}MQ)(PQ)^{-1}$. Hence, $A$ is conjugate to $Q^{-1}MQ$ in $H$. The possible values for $Q$ are
 \[\begin{bmatrix}
1 & 0 \\ 0 & 1
\end{bmatrix},
\quad \begin{bmatrix}
0 & 1 \\ 1 & 0
\end{bmatrix},
\quad \begin{bmatrix}
1 & 1 \\ 0 & 1
\end{bmatrix},
\quad \begin{bmatrix}
0 & 1 \\ 1 & 1
\end{bmatrix},\quad
\begin{bmatrix}
1 & 0 \\ 1 & 1
\end{bmatrix},\quad \begin{bmatrix}
1 & 1 \\ 1 & 0
\end{bmatrix}.\]
Hence, $Q^{-1}MQ$ is either
 \[\begin{bmatrix}
1 & 0 \\ 0 & -1
\end{bmatrix},
\quad \begin{bmatrix}
-1 & 0 \\ 0 & 1
\end{bmatrix},
\quad \begin{bmatrix}
1 & 2 \\ 0 & -1
\end{bmatrix},
\quad \begin{bmatrix}
-1 & -2 \\ 0 & 1
\end{bmatrix},\quad
\begin{bmatrix}
1 & 0 \\ -2 & -1
\end{bmatrix},\quad \begin{bmatrix}
-1 & 0 \\ 2 & 1
\end{bmatrix}.\]
Let $M_1$ and $M_2$ be two different matrices of this list. Then there exist $Q_1$, $Q_2$ such that $Q_1^{-1}MQ_1=M_1$, $Q_2^{-1}MQ_2=M_2$ and $Q_1\not\equiv Q_2\pmod{2}$. If there exists $P\in H$ such that $PM_1P^{-1}=M_2$, then
\begin{align*}
(Q_2PQ_1^{-1})M=Q_2PM_1Q_1^{-1}=Q_2M_2PQ_1^{-1}=M(Q_2PQ_1^{-1}).
\end{align*}
Hence, $Q_2PQ_1^{-1}\in C_{\GL_2(\Z)}(M)$. It is easy to check that
 \[C_{\GL_2(\Z)}(M)=\bigg\{ \begin{bmatrix}
\pm 1 & 0 \\ 0 & \pm 1
\end{bmatrix},\quad \begin{bmatrix}
\pm 1 & 0 \\ 0 & \mp 1
\end{bmatrix} \bigg\}.\]
In particular, $Q_2PQ_1^{-1}\equiv I\pmod 2$. Since $P\equiv I\pmod 2$, we have that $Q_2\equiv Q_1\pmod 2$, a contradiction. Hence, $M_1$ and $M_2$ are not conjugate in~$H$.\qedhere
\end{proof}

\begin{prop}\label{prop-conj-class-elm-ord-2-H-2}
Let $M_1$ and $M_2$ be two different matrices from the following list:
 \[\begin{bmatrix}
1 & 0 \\ 0 & -1
\end{bmatrix},
\quad \begin{bmatrix}
-1 & 0 \\ 0 & 1
\end{bmatrix},
\quad \begin{bmatrix}
1 & 2 \\ 0 & -1
\end{bmatrix},
\quad \begin{bmatrix}
-1 & -2 \\ 0 & 1
\end{bmatrix},\quad
\begin{bmatrix}
1 & 0 \\ -2 & -1
\end{bmatrix},\quad \begin{bmatrix}
-1 & 0 \\ 2 & 1
\end{bmatrix}.\]
Suppose that there exists $P=(p_{ij})\in \GL_2(\Z)$ such that $PM_1P^{-1}=-M_2$ with $p_{11}\equiv p_{12}\equiv p_{22}\equiv 1\pmod 2$ and $p_{21}\equiv 0\pmod 2$. Then
 \[\{M_1,M_2\}\in \bigg\{\bigg\{\begin{bmatrix}
1 & 0 \\ 0 & -1
\end{bmatrix},\quad \begin{bmatrix}
-1 & -2 \\ 0 & 1
\end{bmatrix}\bigg\},\quad \bigg\{\begin{bmatrix}
-1 & 0 \\ 0 & 1
\end{bmatrix},\quad \begin{bmatrix}
1 & 2 \\ 0 & -1
\end{bmatrix}\bigg\}\bigg\}.\]
In both cases we can take
 \[P=\begin{bmatrix}
1 & 1 \\ 0 & -1
\end{bmatrix}.\]
\end{prop}
\begin{proof}
  Denote by $M_i$ the $i$-th matrix of the list, $1\leq i\leq 6$. Let
    \[P_0=
    \begin{bmatrix}
      1&1\\
      0&-1
    \end{bmatrix}.\]

  Suppose first that $P\in \GL_2(\Z)$ satisfies $PM_1P^{-1}=-M_4$ and $p_{11}\equiv p_{12}\equiv p_{22}\equiv 1\pmod {2}$ and $p_{21}\equiv 0\pmod{2}$. Then
  \[0=PM_1+M_4P=
    \begin{bmatrix}
      -2p_{21}&-2p_{12}-2p_{22}\\
      2p_{21}&0
    \end{bmatrix}
  \]
  and so
  \[P=
    \begin{bmatrix}
      p_{11}&p_{12}\\
      0&-p_{12}
    \end{bmatrix}.
  \]
  It follows that $p_{11}$, $p_{12}\in\{-1,1\}$. We have that $P_0M_1P_0^{-1}=-M_4$ and $P_0^2=I$.

  Suppose now that $P\in \GL_2(\Z)$ satisfies $PM_2P^{-1}=-M_3$ and $p_{11}\equiv p_{12}\equiv p_{22}\equiv 1\pmod {2}$ and $p_{21}\equiv 0\pmod{2}$. Then
  \[0=PM_2+M_3P=
    \begin{bmatrix}
      2p_{21}&2p_{12}2p_{22}\\
      -2p_{21}&0
    \end{bmatrix}
  \]
  and so
  \[P=
    \begin{bmatrix}
      p_{11}&p_{12}\\
      0&-p_{12}
    \end{bmatrix}.
  \]
  It follows that $p_{11}$, $p_{12}\in\{-1,1\}$. Again, $P_0M_2P_0^{-1}=-M_3$ and $P_0^2=I$.

We give the details for three representative pairs; the remaining pairs are excluded similarly.

\begin{enumerate}
\item Suppose that there exists $P\in\GL_2(\Z)$ such that $PM_1P^{-1}=-M_2$ and $p_{11}\equiv p_{12}\equiv p_{22}\equiv 1\pmod 2$ and $p_{21}\equiv 0\pmod 2$. Then
 \[0=PM_1+M_2P=\begin{bmatrix}
0 & -2p_{12} \\ 2p_{21} & -0
\end{bmatrix}.\]
Hence, $0=p_{12}\equiv 1\pmod{2}$, a contradiction.
\item Suppose that there exists $P\in\GL_2(\Z)$ such that $PM_4P^{-1}=-M_5$ and $p_{11}\equiv p_{12} \equiv p_{22}\equiv 1\pmod 2$ and $p_{21}\equiv 0\pmod 2$. Then
 \[0=PM_4+M_5P=\begin{bmatrix}
0 & -2p_{11}+2p_{12} \\ -2p_{11}-2p_{21} & -2p_{12}-2p_{21}
\end{bmatrix}.\]
Hence, $1\equiv p_{11}=-p_{21}\equiv 0\pmod{2}$, a contradiction.
\item Suppose that there exists $P\in\GL_2(\Z)$ such that $PM_3P^{-1}=-M_4$ and $p_{11}\equiv p_{12}\equiv p_{22}\equiv 1\pmod 2$ and $p_{21}\equiv 0\pmod 2$. Then
 \[0=PM_3+M_4P=\begin{bmatrix}
-2p_{21} & 2p_{11}-2p_{12}-2p_{22} \\ 2p_{21} & 2p_{21}
\end{bmatrix}.\]
Hence, $0=p_{11}-p_{12}-p_{22}\equiv 1\pmod{2}$, a contradiction.\qedhere
\end{enumerate}
\end{proof}

\begin{prop}\label{prop-conj-class-elm-ord-4-2}
  For $k=1$, $2$, let $A_k=(a_{ij}^k),C_k=(c_{ij}^k)\in\GL_2(\Z)$ of order $4$ and $2$, respectively, $C_kA_kC_k=-A_k$, $a_{11}^k\equiv 1\pmod 4$, $a_{12}^k\equiv 2\pmod 4$, $c_{11}^k\equiv 3\pmod 4$, $c_{12}^k\equiv 0\pmod 4$ and $a_{21}^k$, $c_{21}^k$ odd. Then there exists $P=(p_{ij})\in\GL_2(\Z)$ such that $p_{11}\equiv 1\pmod 4$, $p_{12}\equiv 0 \pmod 4$, $p_{21}$ is even and $p_{22}$ is odd with
\[PA_1P^{-1}=A_2,\quad PC_1P^{-1}=C_2.\]
\end{prop}
\begin{proof}
  Note first that, by Proposition~\ref{prop-finite-conj-class-subgrps-gl2Z}, we have that $A_k^2=-I$ and so $A_k^{-1}=A_k^3=-A_k$ for $k\in\{1,2\}$.
By Proposition~\ref{prop-finite-conj-class-subgrps-gl2Z}, there exists $P\in\GL_2(\Z)$ such that 
\[\conj{P}{\langle A_1,C_1\rangle}=\langle A_2,C_2\rangle.\]
Then, $PA_1P^{-1}$ is either $A_2$ or $A_2^3$. Suppose that $PA_1P^{-1}=A_2^3$ and consider $P'=C_2P$, then $P'A_1P'^{-1}=A_2^{-3}=A_2$. Hence, we can suppose without loss of generality that $PA_1P^{-1}=A_2$. Note also that the $(2,1)$-entry of $A_1^2$ is
\[0=a_{21}^1(a_{11}^1+a_{22}^1)\equiv a_{21}(1+a_{22}^1)\pmod{4},\]
and, since $a_{21}$ is odd, $a_{22}^1\equiv 3\pmod{4}$. If we denote 
 \[P=\begin{bmatrix}
a & b\\c & d
\end{bmatrix},\] 
we have that
\begin{align*}PA_1P^{-1}&\equiv\\
\det(P)&\begin{bmatrix}
ad + bd a_{21}^1 - 2ac - 3bc & 2a^2 + 2ab - b^2 a_{21}^1 \\
d^2 a_{21}^1 - 2c^2 - 2cd & -(ad + bd a_{21}^1 - 2ac - 3bc)
\end{bmatrix}\pmod{4}.
\end{align*}
Since the $(1,2)$- and $(2,1)$-entries must be congruent to $2\pmod{4}$ and odd, respectively, we deduce that $a$ is odd, $b$ is even and $d$ is odd. Now, the $(2,1)$-entry of $C_1^2$ is $0=c_{21}^1(c_{11}^1+c_{22}^1)\equiv c_{21}^1(3+c_{22}^1)\pmod{4}$, and, since $c_{21}^1$ is odd, $c_{22}^1\equiv 1\pmod{4}$. Consequently, 
 \[PC_1P^{-1}\equiv
\det(P)
\begin{bmatrix}
3ad + bd\,c_{21}^1 - bc & -2ab - b^2 c_{21}^1 \\
2cd + d^2 c_{21}^1 & ad - bd\,c_{21}^1 + bc
\end{bmatrix}\pmod{4}.\]
Since $b$ is even, the $(1,2)$-entry is congruent to $0\pmod 4$. Now, the elements of order~$2$ of $\langle A_2, C_2\rangle$ are $A_2^2=-I$, $C_2$, $A_2C_2$, $A_2^2C_2=-C_2$ and $A_2^3C_2$ and the $(1,2)$-entries of $A_2C_2$ and $A_2^3C_2$ are congruent to $2\pmod 4$. Therefore, $PC_1P^{-1}$ is either $C_2$ or $-C_2$. If $PC_1P^{-1}=-C_2$, consider $P'=A_2P$, then $P'C_1P'^{-1}=C_2$ and $P'A_1P'^{-1}=A_2$. Thus, without loss of generality we can suppose that $PA_1P^{-1}=A_2$, $PC_1P^{-1}=C_2$, $a$ is odd, $b$ is even and $d$ is odd.

Suppose that $b\equiv 2\pmod{4}$, and reduce the $(1,1)$-entry of $C_2=PC_1P^{-1}$ mod~$4$, we have that
\begin{align*}
  3&\equiv\det(P)(3ad + bd\,c_{21}^1 - bc)&&\pmod{4}\\
   &\equiv(ad-2c)(-ad+2+2c)&&\pmod{4}\\
   &\equiv 2(ad-2c)-(ad-2c)^2\equiv 2-1\equiv 1&&\pmod{4}.
\end{align*}
This contradiction shows that $b\equiv 0\pmod 4$. If we reduce the $(1,1)$-entry  of $A_2=PA_1P^{-1}$ mod $4$, we obtain
\begin{align*}
  1&\equiv\det(P)(ad+bda_{21}^1-2ac-3bc)&&\pmod{4}\\
  &\equiv ad(ad-2c)&&\pmod{4}\\&\equiv(ad)^2-2adc&&\pmod{4}\\&\equiv 1-2c&&\pmod{4}.
\end{align*}
Hence, $c$ is even. Finally, if $a\equiv 1\pmod 4$ the proof is complete. Suppose now that $a\equiv 3\pmod 4$. We can consider $P'=-P$. Since $P'A_1(P')^{-1}=A_2$, $P'C_1(P')^{-1}=C_2$, $-a\equiv 1\pmod 4$, $-b\equiv 0\pmod 4$, $-c$ is even and $-d$ is odd, we obtain the desired conditions for~$P$.\qedhere
\end{proof}

\section{Proof of Theorem~\ref{teo-A} (abelian case)}\label{sec-abel}

Consider $B$ a skew brace whose additive group is a free abelian group of rank two and $(B/{\Soc(B)},\cdot)$ is a finite abelian group. If we take the lambda map, we have that 
$(B/{\Soc(B)},\cdot)$ is isomorphic to a subgroup of $\Aut(\Z\oplus \Z)\cong \GL_2(\Z)$. Therefore, $(B/{\Soc(B)},\cdot)$ is isomorphic to one of the finite abelian subgroups of $\GL_2(\Z)$, classified in Proposition~\ref{prop-finite-subgrps-gl2Z}. The possible isomorphism classes are:
\[1,\quad C_2,\quad C_3,\quad C_4,\quad C_6,\quad C_2\times C_2\]

If $|B/{\Soc(B)}|=1$, then $B$ is trivial. Let us study the other possibilities.

\subsection{Cyclic case}

The following result gives a necessary and sufficient condition for a map $\lambda\colon (B, {+})\longrightarrow \Aut(B, {+})$ to be the lambda map of a skew brace. One of the implications appears in \cite[Lemma~1.1.17]{Bachiller16-PhD}; we include a proof for completeness.
\begin{lemma}\label{lemma-lambda}
  Consider a group $(B, {+})$, and $\lambda\colon (B, {+})\longrightarrow \Aut(B,{+})$ a map (not necessarily a group homomorphism), and denote by $\lambda_x=\lambda(x)$ for $x\in B$. Then $\lambda$ is the lambda map of a skew brace if and only if for every $x$, $y\in B$, $\lambda_{x+\lambda_x(y)}=\lambda_x\circ \lambda_y$.

  Furthermore, two of these braces defined by means of $\lambda$ and $\lambda'$  are isomorphic if and only if there exists an automorphism $F$ of $(B, {+})$ such that $\lambda'_{F(x)}=F\circ\lambda_x\circ F^{-1}$ for every $x\in B$.
\end{lemma}
\begin{proof}
  If $\lambda$ is the lambda map of a skew brace, its multiplication should be defined as $xy=x+\lambda_x(y)$ for $x$, $y\in B$.
  Note that, given $x$, $y$, $z\in B$,
  \begin{align*}
    x(y+z)&=x+\lambda_x(y+z)=x+\lambda_x(y)+\lambda_x(z)=x+\lambda_x(y)-x+x+\lambda_x(z)\\&=xy-x+xz.
  \end{align*}
  Hence, $(B, {+}, {\cdot})$ is a skew brace if and only if $(B, {\cdot})$ is a group. Let $x$, $y$, $z\in B$. Then
  \begin{align*}
    x(yz)&=x+\lambda_x(yz)=x+\lambda_x(y+\lambda_y(z))=x+\lambda_x(y)+\lambda_x(\lambda_y(z)),\\
    (xy)z&=xy+\lambda_{xy}(z)=x+\lambda_x(y)+\lambda_{x+\lambda_x(y)}(z).
  \end{align*}
  Consequently, the associativity holds if and only if $\lambda_{x+\lambda_x(y)}(z)=\lambda_x(\lambda_y(z))$ for all $x$, $y$, $z\in B$. Therefore, if $(B, {+},{\cdot})$ is a skew brace, the equality $\lambda_{x+\lambda_x(y)}=\lambda_x\circ\lambda_y$ holds for all $x$, $y\in B$. On the other hand, suppose that $\lambda_{x+\lambda_x(y)}=\lambda_x\circ \lambda_y$ for $x$, $y\in B$. Then, given $x\in B$, $x0=x+\lambda_x(0)=x+0=x$. Now $\lambda_x=\lambda_{x0}=\lambda_{x+\lambda_x(0)}=\lambda_x\lambda_0$, and so $\lambda_0$ is the identity map. It follows that $0x=0+\lambda_0(x)=0+x=x$ and so $0$ is the neutral element for the multiplication. Now, given $x\in B$, consider $z=\lambda_x^{-1}(-x)$. Then $xz=x+\lambda_x(z)=x+\lambda_x(\lambda_x^{-1}(-x))=x-x=0$. Since the operation is associative, has a neutral element, and every element has a right inverse, we obtain that $(B, {\cdot})$ is a group and so $(B, {+}, {\cdot})$ is a skew brace.

  For the second claim, we have that $\mu$ is an isomorphism of skew braces if and only if $\mu\in \Aut(B, {+})$ and $\mu(xy)=\mu(x)\mu(y)$ for every $x$, $y\in B$, that is, $\mu(x+\lambda_x(y))=\mu(x)+\mu(\lambda_x(y))$ coincides with $\mu(x)+\lambda'_{\mu(x)}(\mu(y))$. This last condition is equivalent to $\mu\circ \lambda_x=\lambda'_{\mu(x)}\circ \mu$, that is, $\mu\circ \lambda_x\circ \mu^{-1}=\lambda'_{\mu(x)}$ for every $x\in B$.
\end{proof}

\begin{lemma}\label{lemma-skb-1-gen-lambda}
Consider $(B,+)$ a group, $\lambda\in\Aut(B,+)$ of order $t$ (could be infinite) and $m\colon B\rightarrow \Z_t$ ($\Z$ if $t$ is infinite). Define
\[x\cdot y= x+\lambda^{m(x)}(y).\]
Then $(B,+,\cdot)$ is a skew brace if and only if $m(xy)=m(x)+m(y)$ for all $x,y\in B$.
\end{lemma}

\begin{proof}
  By Lemma~\ref{lemma-lambda}, we have that $(B, {+}, {\cdot})$ is a skew brace if and only if $\lambda^{m(xy)}=\lambda^{m(x)}\circ\lambda^{m(y)}$, or, equivalently, $m(xy)=m(x)+m(y)$.
\end{proof}

\begin{lemma}\label{lemma-skb-1-gen-lambda-iso}
Consider $(B,+)$ a group, $\lambda_i\in\Aut(B,+)$ with finite order $t_i$ and $m_i\colon B\rightarrow \Z_{t_i}$, $i=1$, $2$. Define the corresponding skew braces $(B,+,\cdot)$ and $(B,+,\circ)$ as in Lemma~\ref{lemma-skb-1-gen-lambda}. They are isomorphic if and only if there exists $\mu\in\Aut(B,+)$ such that
\[(\mu\circ\lambda_1\circ\mu^{-1})^{m_1(x)}=\lambda_2^{m_2(\mu(x))}\text{ for all }x\in B.\]
\end{lemma}
\begin{proof}
  It is a consequence of the second part of Lemma~\ref{lemma-lambda} with $\lambda(x)=\lambda_1^{m_1(x)}$ and $\lambda'(x)=\lambda_2^{m_2(x)}$.
\end{proof}

\begin{prop}\label{prop-mat-Zt-skb-triv}
Let $A=(a_{ij})\in\GL_2(\Z)$ be an element of finite order $t$. Consider $(B_A^t,+)=\Z\oplus \Z$ and the group homomorphism $m_t\colon B_A^t\rightarrow\Z_t$ given by $m_t(x_1,x_2)=x_1{\mbox{}+t\Z}$. Define
\[x\cdot y= x+A^{m_t(x)}y.\]
Then $(B_A^t,+,\cdot)$ is a skew brace if and only if $a_{11} \equiv 1\pmod{t}$ and $a_{12} \equiv 0\pmod t$. In that case $\Soc(B_A^t)=t\Z\oplus \Z$.
\end{prop}
\begin{proof}
By Lemma~\ref{lemma-skb-1-gen-lambda}, $(B_A^t,+,\cdot)$ is a skew brace if and only if $m_t(xy)=m_t(x)+m_t(y)$ for all $x$, $y\in B_A^t$. Note that $m_t$ is an additive group homomorphism. Take $x$, $y\in B_A^t$, then $xy=x+A^{m_t(x)}y$. Therefore, $m_t(xy)=m_t(x)+m_t(y)$ if and only if $m_t(y)=m_t(A^{m_t(x)}y)$ for all $x$, $y\in B_A^t$. This is equivalent to $m_t(y)=m_t(Ay)$ for all $y\in B_A^t$. If $y=(y_1,y_2)$, $m_t(y)=y_1{\mbox{}+t\Z}$ and $m_t(Ay)=a_{11}y_1+a_{12}y_2{\mbox{}+t\Z}$. 
Suppose that $a_{11}\equiv 1\pmod t$ and $a_{12}\equiv 0\pmod t$, then $m_t(Ay)=y_1{\mbox{}+t\Z}=m_t(y)$ for all $y\in B_A^t$. Suppose that $a_{11}y_1+a_{12}y_2\equiv y_1\pmod t$ for all $y\in B_A^t$. If we take $y=(0,1)$ we have that $a_{12}\equiv 0\pmod t$ and taking $y=(1,0)$ we conclude that $a_{11}\equiv 1 \pmod t$.

Finally, note that if $(B_A^t,+,\cdot)$ is a skew brace, then $\lambda_x=A^{m_t(x)}$ for all $x\in B_A^t$. Therefore, $x\in\Soc(B_A^t)$ if and only if $m_t(x)=x_1+t\Z=0+t\Z$ . Therefore, $\Soc(B_A^t)=t\Z\oplus \Z$.\qedhere
\end{proof}

We shall use the following standard consequence of the Smith normal form. Let $G$ be a free abelian group of rank~$n$, and let $H\le G$ be a subgroup of finite index. Then there exists a basis $\{e_1,\dots, e_n\}$ of $G$ and positive integers $d_1\mid d_2\mid\dots\mid d_n$ such that $H=\langle d_1e_1,\dots, d_n e_n\rangle$ and $G/H\cong C_{d_1}\times\dots\times C_{d_n}$.

\begin{lemma}\label{lemma-cyc-quo-Z-bas}
Let $G=\Z\oplus \Z$ and consider a proper subgroup $H$ of $G$ such that $G/H$ is a finite cyclic group. Then there exists a $\Z$-basis $\{a,b\}$ of $G$ such that $a\notin H$ and $b\in H$.
\end{lemma}
\begin{proof}
  Since $G/H$ is finite and cyclic, the Smith normal form yields a $\Z$-basis $\{a,b\}$ of $G$ and an integer $t>1$ such that $H=\langle ta\rangle\oplus\langle b\rangle$. Therefore $b\in H$, while $a\notin H$, since $a+H$ has order $t$ in $G/H$. Thus, $\{a,b\}$ is the required basis.
\end{proof}

\begin{prop}\label{prop-triv-cyc-Soc-quo-unicity}
Let $B$ be a non-trivial skew brace whose additive group is a free abelian group of rank two and $B/{\Soc(B)}$ is a trivial cyclic skew brace. Then $B$ is isomorphic to $B_A^t$ for some $A\in\GL_2(\Z)$ of order $t$.
\end{prop}
\begin{proof}
Let $t$ be the order of $B/{\Soc(B)}$. If $t=1$, then $B$ would be trivial, so $t>1$. Since $(B/{\Soc(B)},+)$ is cyclic, by Lemma~\ref{lemma-cyc-quo-Z-bas}, there exists a $\Z$-basis $\{a,b\}$ such that $b\in\Soc(B)$.

Given $x\in B$, there exist $\alpha$, $\beta\in\Z$ such that $x=\alpha a+\beta b$. Moreover, there exists $s\in\Soc(B)$ such that $\alpha a= sa^\alpha$. Since $b\in\Soc(B)$ it follows that 
\[x=\alpha a+\beta b=\beta b+\alpha a=(\beta b)(\alpha a)=(\beta b)s a^\alpha,\]
with $(\beta b)s\in\Soc(B)$, Therefore, $\lambda_x=\lambda_{a^\alpha}=\lambda_a^\alpha$.

Consider the group isomorphism of $\Z\oplus\Z$ given by $\alpha a+\beta b\mapsto (\alpha,\beta)$. It induces a skew brace structure in $\Z\oplus\Z$, which is isomorphic to $B$, given by $x\cdot y=x+A^{m_t(x)}y$, where $m_t\colon \Z\oplus \Z\rightarrow \Z_t$, $m_t(x_1,x_2)=x_1{\mbox{}+t\Z}$ and $A$ is the matrix of $\GL_2(\Z)$ of order $t$ such that $\lambda_a=A$ in the $\Z$-basis $\{(1,0),(0,1)\}$. Therefore, $B_A^t$ is a skew brace isomorphic to $B$.\qedhere
\end{proof}

\begin{prop}\label{prop-triv-cyc-skb}
A complete list of representatives of the isomorphism classes of {non-trivial} skew braces of the form $B_A^t$ is obtained by letting $A$ range over the following matrices:
 \[\begin{bmatrix}
-1 & 0 \\ 0 & -1
\end{bmatrix},
\quad \begin{bmatrix}
1 & 0 \\ 0 & -1
\end{bmatrix},
\quad \begin{bmatrix}
-1 & 0 \\ 0 & 1
\end{bmatrix},
\quad \begin{bmatrix}
1 & 2 \\ 0 & -1
\end{bmatrix},
\quad \begin{bmatrix}
1 & 0 \\ 1 & -1
\end{bmatrix},\quad \begin{bmatrix}
1 & -3 \\ 1 & -2
\end{bmatrix}.\]
\end{prop}
\begin{proof}
If $A$ has order $2$ and $B=B_A^2$ is a skew brace, by Proposition~\ref{prop-mat-Zt-skb-triv}, $a_{11}\equiv 1 \pmod 2$ and $a_{12}\equiv 0 \pmod 2$. By Proposition~\ref{prop-conj-class-elm-ord-2-3-Ht}, there exists a matrix $P=(p_{ij})\in GL_2(\Z)$ such that $p_{11}\equiv 1 \pmod 2$ and $p_{12}\equiv 0 \pmod 2$ and 
 \[A_2=PAP^{-1}\in\bigg\{\begin{bmatrix}
-1 & 0 \\ 0 & -1
\end{bmatrix},
\ \begin{bmatrix}
1 & 0 \\ 0 & -1
\end{bmatrix},
\ \begin{bmatrix}
-1 & 0 \\ 0 & 1
\end{bmatrix},
\ \begin{bmatrix}
1 & 2 \\ 0 & -1
\end{bmatrix},
\ \begin{bmatrix}
1 & 0 \\ 1 & -1
\end{bmatrix} \bigg\}.\]
Note that, analogously to the proof of Proposition~\ref{prop-mat-Zt-skb-triv}, $m_2(x)=m_2(Px)$ for all $x\in B$ since $p_{11}\equiv 1\pmod 2$ and $p_{12}\equiv 0\pmod 2$. Therefore, by Lemma~\ref{lemma-skb-1-gen-lambda-iso}, $B_A^2$ is isomorphic to $B_{A_2}^2$. Finally, suppose that there exist two different matrices $A_2$, $A_2'$ in that list such that the skew braces $B_{A_2}^2$ and $B_{A_2'}^2$ are isomorphic. Then by Lemma~\ref{lemma-skb-1-gen-lambda-iso}, there exists $P\in\GL_2(\Z)$ such that $(PA_2P^{-1})^{m_2(x)}={(A_2')}^{m_2(Px)}$ for all $x\in B$. Since $PA_2P^{-1}$ and $A_2'$ have order $2$, we have that $PA_2P^{-1}=A_2'$ and $m_2(x)=m_2(Px)$ for all $x\in B_{A_2}^2$. Analogously to the proof of Proposition~\ref{prop-mat-Zt-skb-triv}, we have that $p_{11}\equiv 1 \pmod 2$ and $p_{12}\equiv 0\pmod 2$. Hence, this is a contradiction with Proposition~\ref{prop-conj-class-elm-ord-2-3-Ht}.

If $A$ has order $3$ and $B_A^3$ is a skew brace, by Proposition~\ref{prop-mat-Zt-skb-triv}, $a_{11}\equiv 1\pmod 3$ and $a_{12}\equiv 0 \pmod 3$. By Proposition~\ref{prop-conj-class-elm-ord-2-3-Ht}, there exists a matrix $P=(p_{ij})\in GL_2(\Z)$ such that $p_{11}\equiv 1\pmod 3$ and $p_{12}\equiv 0\pmod 3$ and 
 \[A_3=PAP^{-1}=\begin{bmatrix}
1 & -3 \\ 1 & -2
\end{bmatrix}.\]
Note that, as in the proof of Proposition~\ref{prop-mat-Zt-skb-triv}, $m_3(x)=m_3(Px)$ for all $x\in B$ since $p_{11}\equiv 1\pmod 3$ and $p_{12}\equiv 0\pmod 3$. Therefore, by Lemma~\ref{lemma-skb-1-gen-lambda-iso}, $B_A^3$ is isomorphic to $B_{A_3}^3$.

If $A$ has order $4$ and $B_A^4$ is a skew brace, by Proposition~\ref{prop-finite-elm-gl2Z}, there exist  $k$, $s$, $p\in\Z$ such that $k^2+ps =-1$ and, by Proposition~\ref{prop-mat-Zt-skb-triv}, $k\equiv 1\pmod 4$ and $s\equiv 0\pmod 4$. Therefore, $-1\equiv 1 \pmod 4$, which is a contradiction.

If $A$ has order $6$ and $B_A^6$ is a skew brace, then, by Proposition~\ref{prop-finite-elm-gl2Z}, there exist $n$, $u$, $v\in\Z$ such that $n^2-n+uv=-1$ and, by Proposition~\ref{prop-mat-Zt-skb-triv}, $n\equiv 1\pmod 6$ and $u\equiv 0 \pmod 6$. Therefore, $-1=n^2-n+uv\equiv 0 \pmod 6$, which is a contradiction.\qedhere
\end{proof}

\begin{lemma}\label{lemma-non-triv-skb-cyc}
Let $B$ be a non-trivial skew brace with abelian additive group and multiplicative group isomorphic to one of $C_2$, $C_3$, $C_4$ and $C_6$. Then necessarily $(B,+)\cong C_2\times C_2$, $(B,{\cdot})\cong C_4$ and $\lvert{\Soc(B)}\rvert=2$.
\end{lemma}
\begin{proof}
The result follows by \cite[Proposition~2.4]{Bachiller15} and \cite[Theorem]{AcriBonatto20-commalg-pq}.\qedhere
\end{proof}

\begin{prop}\label{prop-mat-Z4-skb-non-triv}
Consider
 \[A=\begin{bmatrix}
k & s \\ p & -k
\end{bmatrix}
\]
with $k$, $s$, $p\in\Z$, $k^2+ps=-1$, $(B_{A}^{4(2)},+)\cong\Z\oplus\Z$ and $m\colon B_{A}^{4(2)}\rightarrow \Z_4$ given by 
\[m(x_1,x_2)=x_1^2+2x_2{\mbox{}+4\Z}.\]
Define
\[x\cdot y=x+A^{m(x)}y.\]
Then $(B_{A}^{4(2)},+,\cdot)$ is a skew brace if and only if $k$ and $p$ are odd and $s$ is even. In that case, \[\Soc(B_{A}^{4(2)})=2\Z\oplus 2\Z.\]
\end{prop}
\begin{proof}
By Lemma~\ref{lemma-skb-1-gen-lambda}, $B_{A}^{4(2)}$ is a skew brace if and only if $m(xy)=m(x)+m(y)$ for all $x,y\in B_{A}^{4(2)}$. Suppose that it is a skew brace, and consider $x=y=(1,0)$, then 
\begin{align*}
2{\mbox{}+4\Z}&=m(x)+m(y)=m(xy)=m(1+k,p)=(1+k)^2+2p{\mbox{}+4\Z}\\&=1+2k+k^2+2p{\mbox{}+4\Z}=k^2+2(k+p)+1{\mbox{}+4\Z}.
\end{align*}
Therefore, $k^2+2(k+p)\equiv 1\pmod{4}$. Since $k^2\equiv 0\pmod{4}$ or $k^2\equiv 1\pmod{4}$ and $2(k+p)\equiv 0\pmod{4}$ or $2(k+p)\equiv 2\pmod{4}$, the only possibilities are $k^2\equiv 1\pmod{4}$ and $k+p\equiv 2\pmod{4}$. Hence, $k$ and $p$ are odd. Analogously with $x=(1,0)$ and $y=(0,1)$ we conclude that $s$ is even.

Now suppose that $k$ and $p$ are odd and $s$ is even and take $x=(x_1,x_2)$, $y=(y_1,y_2)\in B_{A}^{4(2)}$. If $x_1$ is even, we have that $m(x)\in\{0+4\Z,2+4\Z\}$, therefore, $xy=(x_1\pm y_1,x_2\pm y_2)$. Hence,
\begin{align*}
m(xy)&=(x_1\pm y_1)^2+2x_2\pm 2y_2+4\Z=x_1^2\pm 2x_1y_1+y_1^2+2x_2\pm 2y_2+4\Z\\&=x_1^2+2x_2+y_1^2\pm 2y_2+4\Z=m(x)+m(y).
\end{align*}
The last equality follows since $-2\equiv 2  \pmod 4$ and $2x_1\equiv 0\pmod{4}$.

If $x_1$ is odd, we have that $m(x)=1,3$, hence, $A^{m(x)}=\pm A$. Therefore,
\[xy=(x_1\pm (ky_1+ sy_2),x_2\pm py_1\mp ky_2).\]
Hence, using that $2x_1\equiv 2k\equiv 2p\equiv 2\pmod{4}$, $k^2\equiv 1\pmod{4}$, $s^2\equiv 0\pmod 4$ and $2s\equiv 0\pmod{4}$,
\begin{align*}
m(xy)&=(x_1\pm (ky_1+ sy_2))^2+2(x_2\pm py_1\mp ky_2)+4\Z\\&=
x_1^2+ 2x_1(ky_1+sy_2)+(ky_1+sy_2)^2+2x_2+2py_1+2ky_2+4\Z\\&=
x_1^2+2y_1+y_1^2+2x_2+2y_1+2y_2+4\Z=m(x)+m(y).
\end{align*}

Let $x\in B_{A}^{4(2)}$, then $\lambda_x=A^{m(x)}$. Hence, $x$ is in the socle if and only if $x_1^2+2x_2=m(x)=0$ mod $4$. This happens if and only if $x_1$ and $x_2$ are even. Therefore, $\Soc(B_{A}^{4(2)})=2\Z\oplus 2\Z$.\qedhere
\end{proof}

Given a skew brace $B$, since $\Soc(B)$ is an ideal, we can define the \emph{socle series} as follows
\[\Soc_1(B)=\Soc(B),\quad \Soc_{n+1}(B)/\Soc_n(B)=\Soc(B/\Soc_n(B)),\;n\geq 1.\]
Also, given a subset $X\subseteq B$, we denote by $\langle X\rangle_+$ and $\langle X\rangle_\bullet$ to the subgroups of $(B,+)$, $(B,\cdot)$ generated by $X$, respectively.

\begin{prop}
Let $B$ be a non-trivial skew brace whose additive group is a free abelian group of rank two and $B/{\Soc(B)}$ is a non-trivial skew brace with cyclic multiplicative group. Then $B$ is isomorphic to $B_{A}^{4(2)}$ for some $A\in\GL_2(\Z)$ of order $4$.
\end{prop}
\begin{proof}
By Proposition~\ref{prop-finite-subgrps-gl2Z} and Lemma~\ref{lemma-non-triv-skb-cyc},
 \[(B/{\Soc(B)},+)\cong C_2\times C_2,\;(B/{\Soc(B)},\cdot)\cong C_4\]
and $|{\Soc_2(B)}/{\Soc(B)}|=2$. Therefore, $B/{\Soc_2(B)}$ is the trivial skew brace associated with $C_2$. By Lemma~\ref{lemma-cyc-quo-Z-bas}, there exists a $\Z$-basis $\{a,b\}$ such that $a\notin \Soc_2(B)$ and $b\in\Soc_2(B)$. If $b\in\Soc(B)$, then $\langle a+\Soc(B)\rangle_+=(B/{\Soc(B)},+)$, which is a contradiction. Hence, $b\notin \Soc(B)$.  Moreover, $\langle a^2+\Soc(B)\rangle_\bullet=(\Soc_2(B)/{\Soc(B)},\cdot)$, which implies that $a^2+\Soc(B)=b+\Soc(B)$ and $\lambda_b=\lambda_a^2$.

Take $x=\alpha a+\beta b\in B$. Since $b\in\Soc_2(B)$, $\beta b+\alpha a=b^\beta(\alpha a)s$  for some $s\in \Soc(B)$. Therefore, $\lambda_x=\lambda_b^\beta \lambda_{\alpha a}=\lambda_a^{2\beta}\lambda_{\alpha a}$. Note that $\Soc(B)=2B$ since $(B/{\Soc(B)},+)\cong C_2\times C_2$, therefore, if $\alpha=2r$, then $\lambda_{\alpha a}=\id$ and if $\alpha=2r+1$, then $\lambda_{\alpha a}=\lambda_{2ra}\lambda_a=\lambda_a$, this proves that $\lambda_{\alpha a}=\lambda_a^{\alpha^2}$. In conclusion, $\lambda_x=\lambda_a^{\alpha^2+2\beta}$.

Consider the group isomorphism of $\Z\oplus\Z$ given by $\alpha a+\beta b\mapsto (\alpha,\beta)$. It induces a skew brace structure in $\Z\oplus\Z$, which is isomorphic to $B$, given by $x\cdot y=x+A^{m(x)}y$, where $m\colon \Z\oplus \Z\rightarrow \Z_4$ is defined by $m(x_1,x_2)=x_1^2+2x_2+4\Z$ and $A$ is the matrix of $\GL_2(\Z)$ of order $4$ such that $\lambda_a=A$ in the $\Z$-basis $\{(1,0),(0,1)\}$. Therefore, $B_{A}^{4(2)}$ is a skew brace isomorphic to~$B$.\qedhere
\end{proof}

\begin{lemma}\label{lemma-mat-Z4-skb-non-triv-iso}
Consider $A=(a_{ij})\in\GL_2(\Z)$ and $m\colon \Z\oplus\Z\rightarrow \Z_4$ given by 
\[m(x_1,x_2)=x_1^2+2x_2+4\Z\text{ for all }(x_1,x_2)\in\Z\oplus\Z.\]
Then $m(Ax)=m(x)$ for all $x\in \Z\oplus\Z$ if and only if $A\equiv I\pmod{2}$.
\end{lemma}
\begin{proof}
Suppose that $m(Ax)=m(x)$ for all $x\in \Z\oplus \Z$ and consider $x=(1,0)$ and $y=(0,1)$. Then
\begin{align*}
1+4\Z&=m(x)=m(Ax)=m(a_{11},a_{21})=a_{11}^2+2a_{21}+4\Z.\\
2+4\Z&=m(y)=m(Ay)=m(a_{12},a_{22})=a_{12}^2+2a_{22}+4\Z.
\end{align*}
Observe that $a_{11}^2+4\Z$, $a_{12}^2+4\Z\in\{0+4\Z,1+4\Z\}$ and $2a_{21}+4\Z$, $2a_{22}+4\Z\in \{0+4\Z,2+4\Z\}$. Hence, the only possibilities are $a_{11}\equiv a_{22}\equiv 1\pmod 2$ and $a_{12}\equiv a_{21}\equiv 0\pmod 2$. 

Now, suppose that $a_{11}\equiv a_{22}\equiv 1\pmod 2$ and $a_{12}\equiv a_{21}\equiv 0\pmod 2$. Then, given $(x_1,x_2)\in\Z\oplus\Z$,
\begin{align*}
m(A(x_1,x_2))&=(a_{11}x_1+a_{12}x_2)^2+2(a_{21}x_1+a_{22}x_2)\\&=a_{11}^2x_1^2+2a_{11}a_{12}x_1x_2+a_{12}^2x_2^2+2a_{21}x_1+2a_{22}x_2\\&=x_1^2+2x_2=m(x_1,x_2).\qedhere
\end{align*}
\end{proof}

\begin{prop}\label{prop-mat-Z4-skb-non-triv-iso}
All skew braces of the form $B_{A}^{4(2)}$ are isomorphic.
\end{prop}
\begin{proof}
Let $m\colon \Z\oplus\Z\rightarrow \Z_4$ be given by $m(x_1,x_2)=x_1^2+2x_2+4\Z$ for all $(x_1,x_2)\in\Z\oplus\Z$. Consider $A_1$, $A_2\in\GL_2(\Z)$ of order $4$ such that $B_{A_1}^{4(2)}$ and $B_{A_2}^{4(2)}$ are skew braces. By Lemma~\ref{lemma-mat-Z4-skb-non-triv-iso} and Proposition~\ref{prop-conj-class-elm-ord-4-H}, there exists $P\in\GL_2(\Z)$ such that $PA_1P^{-1}=A_2$ and $m(Px)=m(x)$ for all $x\in\Z\oplus\Z$. Therefore, by Lemma~\ref{lemma-skb-1-gen-lambda-iso}, $B^{4(2)}_{A_1}\cong B_{A_2}^{4(2)}$.\qedhere
\end{proof}
\begin{ex}
In particular, we can take 
$B^{4(2)}_{A}$ with
 \[A=\begin{bmatrix}
1 & -2 \\ 1 & -1
\end{bmatrix} .\]
\end{ex}

\subsection{Elementary abelian case}
\begin{lemma}\label{lemma-skb-2-gen-comm-lambda}
Consider $(B,+)$ a group, $\lambda_1$, $\lambda_2\in\Aut(B,+)$ different automorphisms of order $t_1$ and $t_2$ (eventually infinite), respectively, and $m_i\colon B\rightarrow \Z_{t_i}$ ($\Z$ in the infinite case). Suppose that $\lambda_1\circ\lambda_2=\lambda_2\circ\lambda_1$ and $\langle \lambda_1\rangle\cap\langle\lambda_2\rangle=1$. Define
\[x\cdot y= x+(\lambda_1^{m_1(x)}\circ \lambda_2^{m_2(x)})(y).\]
Then $(B,+,\cdot)$ is a skew brace if and only if $m_i(xy)=m_i(x)+m_i(y)$ for all $x$, $y\in B$ and $1\leq i\leq 2$.
\end{lemma}
\begin{proof}
  By Lemma~\ref{lemma-lambda}, it is enough to check that
  \[\lambda_1^{m_1(xy)}\circ\lambda_2^{m_2(xy)}=(\lambda_1^{m_1(x)}\circ\lambda_2^{m_2(x)})\circ(\lambda_1^{m_1(y)}\circ\lambda_2^{m_2(y)}),\]
  that is, $\lambda_1^{m_1(xy)}\circ\lambda_2^{m_2(xy)}=\lambda_1^{m_1(x)+m_1(y)}\circ\lambda_2^{m_2(x)+m_2(y)}$. As $\langle \lambda_1\rangle\cap\langle\lambda_2\rangle=1$, this is equivalent to $m_i(xy)=m_i(x)+m_i(y)$ for all $x$, $y\in B$ and $1\le i\le 2$.
\end{proof}

\begin{lemma}\label{lemma-skb-2-gen-comm-lambda-iso}
Consider $(B,+)=\Z\oplus\Z$, $A_i\in\GL_2(\Z)$ of order $2$ different from $-I$ and $m_i\colon B\rightarrow \Z_2$ surjective maps, $i=1,2$. Define two skew braces $(B,+,\cdot)$ and $(B,+,\circ)$ where
\[x\cdot y=x+(-1)^{m_1(x)}A_1^{m_2(x)}(y),\quad x\circ y=x+(-1)^{m_1(x)}A_2^{m_2(x)}(y).\]
They are isomorphic if and only if there exists $P\in\GL_2(\Z)$ such that one of the following statements happens:
\begin{enumerate}
\item $PA_1P^{-1}=A_2$, $m_1(x)=m_1(Px)$ and $m_2(x)=m_2(Px)$ for all $x\in B$.
\item $PA_1P^{-1}=-A_2$, $m_1(x)+m_2(x)=m_1(Px)$ and $m_2(x)=m_2(Px)$ for all $x\in B$.
\end{enumerate}
\end{lemma}
\begin{proof}
  By Lemma~\ref{lemma-lambda} applied to
  \[\lambda(x)=(-1)^{m_1(x)}A_1^{m_2(x)},\qquad \lambda'(x)=(-1)^{m_1(x)}A_2^{m_2(x)},\]
  we obtain that both braces are isomorphic if and only if there exists $P\in \GL_2(\Z)$ such that
  \begin{equation}
    (-1)^{m_1(x)}(PA_1P^{-1})^{m_2(x)}=(-1)^{m_1(Px)}A_2^{m_2(Px)}\text{ for all }x\in B.\label{eq--1A1}
  \end{equation}
  Equation~\eqref{eq--1A1} is trivially satisfied if we suppose any of the statements. Hence, assume that Equation~\eqref{eq--1A1} holds. If $m_2(x)=0+2\Z$, then
\[(-1)^{m_1(x)}I=(-1)^{m_1(x)}(PA_1P^{-1})^{m_2(x)}=(-1)^{m_1(Px)}A_2^{m_2(Px)}.\]
Since $A_2\neq \pm I$, we have that $m_2(Px)=0$. If $m_2(x)=1+2\Z$, then $m_2(Px)=1$, because otherwise $A_1=\pm I$. Hence, $m_2(x)=m_2(Px)$.

Since $m_2$ is surjective, there exists $x\in B$ such that $m_2(x)=1+2\Z$. Hence, $PA_1P^{-1}=\pm A_2$.
\begin{enumerate}
\item Suppose that $PA_1P^{-1}=A_2$. Then $(-1)^{m_1(Px)}=(-1)^{m_1(x)}$ for all $x\in B$, thus $m_1(x)=m_1(Px)$.
\item Suppose that $PA_1P^{-1}=-A_2$. Then $(-1)^{m_1(Px)}=(-1)^{m_1(x)+m_2(x)}$ for all $x\in B$, thus $m_1(x)+m_2(x)=m_1(Px)$.\qedhere
\end{enumerate}
\end{proof}

\begin{prop}\label{prop-mat-Z2Z2-skb-triv}
Let $A=(a_{ij})\in\GL_2(\Z)$ be a matrix of order $2$ different from $-I$. Consider $(B^{22(1)}_{A},+)=\Z\oplus \Z$ and the additive group homomorphism $m_i\colon B^{22(1)}_{A}\rightarrow\Z_2$ given by $m_i(x_1,x_2)=x_i+2\Z$. Define
\[x\cdot y= x+((-1)^{m_1(x)}A^{m_2(x)})y.\]
Then $(B^{22(1)}_{A},+,\cdot)$ is a skew brace if and only if $a_{11}$ and $a_{22}$ are odd, and $a_{12}$ and $a_{21}$ are even. In that case, $\Soc(B^{22(1)}_{A})=2\Z\oplus 2\Z$.
\end{prop}
\begin{proof}
  We apply Lemma~\ref{lemma-skb-2-gen-comm-lambda}. If $a_{11}\equiv a_{22}\equiv 1\pmod{2}$ and $a_{12}\equiv a_{21}\equiv 0\pmod{2}$, we have that given $x$, $y\in B^{22(1)}_{A}$, $xy\equiv x+y\pmod{2}$ (with the congruence understood componentwise), and so $m_i(xy)=m_i(x)+m_i(y)$ for $1\le i\le 2$. Conversely, suppose that $m_i(xy)=m_i(x)+m_i(y)$ for $1\le i\le 2$. If we consider $x=(0,1)$ and $y=(1,0)$, we have that $xy=(a_{11},1+a_{21})$ and so
  \begin{align*}
    1+2\Z=0+1+2\Z&=m_1(x)+m_1(y)=m_1(xy)=a_{11}+2\Z,\\
    1+2\Z=1+0+2\Z&=m_2(x)+m_2(y)=m_2(xy)=1+a_{21}+2\Z,    
  \end{align*}
  this implies that $a_{11}\equiv 1\pmod{2}$ and $a_{21}\equiv 0\pmod{2}$. If we now consider $x=y=(0,1)$ we have that $xy=(a_{12},1+a_{22})$ and so
  \begin{align*}
    0+2\Z=0+0+2\Z&=m_1(x)+m_1(y)=m_1(xy)=a_{12}+2\Z,\\
    0+2\Z=1+1+2\Z&=m_2(x)+m_2(y)=m_2(xy)=1+a_{22}+2\Z,
  \end{align*}
  this implies that $a_{12}\equiv 0\pmod{2}$ and $a_{22}\equiv 1\pmod{2}$, as desired.
\end{proof}

\begin{prop}\label{prop-elemab-Soc-triv-quo-unicity}
Let $B$ be a skew brace whose additive group is a free abelian group of rank two and $B/{\Soc(B)}$ is the trivial skew brace associated with a non-cyclic elementary abelian group. Then $B$ is isomorphic to $B_A^{22(1)}$ for some $A\in\GL_2(\Z)$ of order $2$.
\end{prop}
\begin{proof}
By Proposition~\ref{prop-finite-subgrps-gl2Z}, $(B/{\Soc(B)},\cdot)\cong C_2\times C_2$, hence, $B/{\Soc(B)}$ is the trivial skew brace associated with $C_2\times C_2$. 

Consider a $\Z$-basis $\{a,b\}$. Then we have that 
\[B/{\Soc(B)}=\{0+\Soc(B),a+\Soc(B),b+\Soc(B), a+b+\Soc(B)\}.\]
 Therefore, by Proposition~\ref{prop-C22-subgrps-gl2Z}, either $a$, $b$ or $a+b$ has a lambda map such that $x\mapsto -x$ for all $x\in B$. Since every pair of elements from $\{a,b,a+b\}$ forms a $\Z$-basis, let us suppose, without loss of generality, that $\lambda_a(x)=-x$. %

Let $x=\alpha a+\beta b\in B$. Since $B/{\Soc(B)}$ is trivial, there exists $s\in \Soc(B)$ such that $x=a^\alpha b^\beta s$, therefore, $\lambda_x=\lambda_a^{\alpha}\circ\lambda_b^\beta=(-1)^\alpha \lambda_b^\beta$. 

Consider the group isomorphism of $\Z\oplus\Z$ given by $\alpha a+\beta b\mapsto (\alpha,\beta)$. It induces a skew brace structure in $\Z\oplus\Z$, which is isomorphic to $B$, given by $x\cdot y=x+(-1)^{m_1(x)}{A}^{m_2(x)}y$, %
$m_i\colon \Z\oplus \Z\rightarrow \Z_2$, $m_i(x_1,x_2)=x_i+2\Z$ and $A$ is the matrix of $\GL_2(\Z)$ of order $2$ such that $\lambda_b=A$ in the $\Z$-basis $\{(1,0),(0,1)\}$. Therefore, $B^{22(1)}_{A}$ is a skew brace isomorphic to $B$.\qedhere
\end{proof}

\begin{prop}
A complete list of representatives of the isomorphism classes of skew braces of the form $B_A^{22(1)}$ is obtained by letting $A$ range over the following matrices:
 \[
\begin{bmatrix}
1 & 0 \\ 0 & -1
\end{bmatrix},
\quad \begin{bmatrix}
-1 & 0 \\ 0 & 1
\end{bmatrix},
\quad \begin{bmatrix}
1 & 0 \\ -2 & -1
\end{bmatrix},
\quad \begin{bmatrix}
-1 & 0 \\ 2 & 1
\end{bmatrix}.\]
\end{prop}
\begin{proof}
Define $m_i\colon \Z\oplus\Z\rightarrow \Z_2$ given by $m_i(x_1,x_2)=x_i+2\Z$, $i=1$, $2$. Consider $P\in\GL_2(\Z)$. Analogously to Proposition~\ref{prop-mat-Z2Z2-skb-triv}: %
\begin{enumerate}
\item  $m_i(Px)=m_i(x)$ for all $x\in \Z\oplus\Z$ and $i=1$, $2$ if and only if $P\equiv I\pmod 2$. 
\item $m_1(x)+m_2(x)=m_1(Px)$ and $m_2(x)=m_2(Px)$ for all $x\in \Z\oplus\Z$ if and only if $p_{11}\equiv p_{12}\equiv p_{22}\equiv 1\pmod 2$ and $p_{21}\equiv 0\pmod 2$.
\end{enumerate}
By Proposition~\ref{prop-mat-Z2Z2-skb-triv}, the matrices $A\in\GL_2(\Z)$ such that $B_A^{22(1)}$ is a skew brace are congruent to $I\pmod{2}$. Hence, the result follows from Lemma~\ref{lemma-skb-2-gen-comm-lambda-iso}, Proposition~\ref{prop-conj-class-elm-ord-2-H} and Proposition~\ref{prop-conj-class-elm-ord-2-H-2}.
\end{proof}

\begin{lemma}\label{lemma-non-triv-skb-elemab}
Let $B$ be a non-trivial skew brace with multiplicative group isomorphic to $C_2\times C_2$. Then $(B,+)\cong C_4$ and $\lvert\Soc(B)\rvert=2$.
\end{lemma}
\begin{proof}
The result follows by \cite[Proposition~2.4]{Bachiller15}.\qedhere
\end{proof}

\begin{prop}\label{prop-mat-Z2Z2-skb-non-triv}
Consider
 \[A=\begin{bmatrix}
k & s \\ p & -k
\end{bmatrix}\]
with $k,s,p\in\Z$, $k^2+ps=-1$, $(B^{22(2)}_{A},+)=\Z\oplus\Z$ and $m_i\colon B^{22(2)}_{A}\rightarrow \Z_2$, $i=1$, $2$ given by 
\[m_1(x_1,x_2)=x_1+2\Z,\quad m_2(x_1,x_2)=\frac{x_1(x_1-1)}{2}+2\Z.\]
 Define
\[x\cdot y=x+(-1)^{m_1(x)}A^{m_2(x)}y.\]
Then $(B^{22(2)}_{A},+,\cdot)$ is a skew brace if and only if $k\equiv 1\pmod 4$ and $s\equiv 0\pmod 4$. Moreover, \[\Soc(B^{22(2)}_{A})=4\Z\oplus\Z.\]
\end{prop}
\begin{proof}
  By Proposition~\ref{prop-C22-subgrps-gl2Z}, $\langle A,-I\rangle\cong C_2\times C_2$, therefore, by Lemma~\ref{lemma-skb-2-gen-comm-lambda}, $B^{22(2)}_{A}$ is a skew brace if and only if $m_i(xy)=m_i(x)+m_i(y)$ for all $x$, $y\in B^{22(2)}_{A}$, $i=1$, $2$. For $i=1$ the equality holds, analogously to Proposition~\ref{prop-mat-Z2Z2-skb-triv}, if and only if $k$ is odd and $s$ is even (we argue with $x=(2,0)$ instead of with $x=(1,0)$).

Suppose that $B^{22(2)}_{A}$ is a skew brace, then $k$ is odd, therefore, there exists $q\in\Z$ and $r\in\{1,3\}$ such that $k=4q+r$. Moreover, $k+2$ is odd. Consider $x=(2,0)$ and $y=(1,0)$, then $m_2(x)+m_2(y)=1+2\Z$ and
 \begin{align*}
   1+2\Z&=m_2(xy)=m_2(2+k,p)=\frac{(2+k)(1+k)}{2}+2\Z\\
   &=(2+k)\frac{4q+r+1}{2}+2\Z=2q+\frac{r+1}{2}+2\Z=\frac{r+1}{2}+2\Z.
\end{align*}
The only possibility is that $r\equiv 1 \pmod 4$, and $k\equiv 1\pmod 4$. Analogously, with $y=(0,1)$ we obtain that $s\equiv 0\pmod 4$.

Now, suppose that $k\equiv 1\pmod 4$ and $s\equiv 0\pmod 4$, then $k$ is odd and $s$ is even, hence, the equality for $i=1$ holds. Now, consider $x=(x_1,x_2),y=(y_1,y_2)\in B^{22(2)}_{A}$. Then
\[m_2(y)=\frac{y_1(y_1-1)}{2}+2\Z=
  \begin{cases}
    \frac{y_1}{2}+2\Z&\text{if $y_1$ is even,}\\
    \frac{y_1-1}{2}+2\Z&\text{if $y_1$ is odd.}
   \end{cases}
\]
Suppose that $x_1\equiv 0\pmod 4$, then $m_1(x)=0+2\Z$, therefore,
 \begin{align*}
   m_2(xy)&=\frac{(x_1+y_1)(x_1+y_1-1)}{2}+2\Z\\
          &=
            \begin{cases}
              \frac{x_1+y_1}{2}+2\Z=\frac{x_1}{2}+\frac{y_1}{2}+2\Z=\frac{y_1}{2}+2\Z&\text{if $y_1$ is even,}\\
              \frac{x_1+y_1-1}{2}+2\Z=\frac{x_1}{2}+\frac{y_1-1}{2}+2\Z=\frac{y_1-1}{2}+2\Z&\text{if $y_1$ is odd.}
            \end{cases}
\end{align*}
Hence, $m_2(x)+m_2(y)=m_2(xy)$. Suppose now that $x_1\equiv 1\pmod{4}$. Then $m_1(x)=1+2\Z$, therefore,
\begin{align*}
  m_2(xy)&=\frac{(x_1-y_1)(x_1-y_1-1)}{2}+2\Z\\
  &=
    \begin{cases}
      \frac{x_1-y_1-1}{2}+2\Z=\frac{x_1-1}{2}+\frac{y_1}{2}+2\Z=\frac{y_1}{2}+2\Z&\text{if $y_1$ is even,}\\
      \frac{x_1-y_1}{2}+2\Z=\frac{x_1-1}{2}+\frac{y_1-1}{2}+2\Z=\frac{y_1-1}{2}+2\Z&\text{if $y_1$ is odd.}
    \end{cases}
\end{align*}

Since $k\equiv 1\pmod 4$, there exists $q\in\Z$ such that $k=4q+1$. If $y_1$ is even, then
 \[\frac{ky_1}{2}+2\Z=\frac{4qy_1+y_1}{2}+2\Z=2qy_1+\frac{y_1}{2}+2\Z=\frac{y_1}{2}+2\Z.\]
 If $y_1$ is odd, then
 \[\frac{ky_1-1}{2}+2\Z=\frac{4qy_1+y_1-1}{2}+2\Z=\frac{y_1-1}{2}+2\Z.\]

Now, suppose that $x_1\equiv 2\pmod 4$, then $m_2(x)=1+2\Z$ and
 \begin{align*}
   m_2(xy)&=\frac{(x_1+ky_1+sy_2)(x_1+ky_1+sy_2-1)}{2}\\&=
   \begin{cases}
     \frac{x_1+ky_1+sy_2}{2}+2\Z&\text{if $y_1$ is even,}\\
     \frac{x_1+ky_1+sy_2-1}{2}+2\Z&\text{if $y_1$ is odd.}
   \end{cases}\\
          &=
               \begin{cases}
     \frac{x_1}{2}+\frac{ky_1}{2}+\frac{s}{2}y_2+2\Z&\text{if $y_1$ is even,}\\
     \frac{x_1}{2}+\frac{ky_1-1}{2}+\frac{s}{2}y_2+2\Z&\text{if $y_1$ is odd.}
   \end{cases}\\
          &=
               \begin{cases}
     1+\frac{y_1}{2}+2\Z&\text{if $y_1$ is even,}\\
     1+\frac{y_1-1}{2}+2\Z&\text{if $y_1$ is odd.}
   \end{cases}
\end{align*}
Therefore, $m_2(x)+m_2(y)=m_2(xy)$. For $x_1\equiv 3\pmod 4$, the calculation is analogous.

On the other hand, $x\in\Soc(B^{22(2)}_{A})$ if and only if $(-1)^{m_1(x)}A^{m_2(x)}=I$. This is equivalent to $m_1(x)=m_2(x)=0+2\Z$. Hence, $x$ is in the socle if and only if $x_1\equiv 0\pmod 4$. Hence, $\Soc(B^{22(2)}_{A})=4\Z\oplus\Z$.\qedhere
\end{proof}

\begin{prop}\label{prop-elemab-Soc-non-triv-quo-unicity}
Let $B$ be a skew brace whose additive group is a free abelian group of rank two and $B/{\Soc(B)}$ is a non-trivial skew brace whose multiplicative group is isomorphic to $C_2\times C_2$. Then $B$ is isomorphic to $B^{22(2)}_{A}$ for some $A\in\GL_2(\Z)$ of order $2$.
\end{prop}
\begin{proof}
By Proposition~\ref{prop-finite-subgrps-gl2Z}, $(B/{\Soc(B)},{\cdot})\cong C_2\times C_2$, hence, by Lemma~\ref{lemma-non-triv-skb-elemab}, $(B/{\Soc(B)},{+})\cong C_4$ and $\lvert\Soc_2(B)/{\Soc(B)}\rvert=2$. By Lemma~\ref{lemma-cyc-quo-Z-bas}, there exists a $\Z$-basis $\{a,b\}$ such that $a\notin \Soc(B)$ and $b\in\Soc(B)$. We have that 
\[B/{\Soc(B)}=\{0+\Soc(B), a+\Soc(B),2a+\Soc(B), 3a+\Soc(B)\}.\]
Therefore, by Proposition~\ref{prop-C22-subgrps-gl2Z}, either $a$, $2a$, or $3a$ has a lambda map of the form $x\mapsto -x$ for all $x\in B$. Suppose that $\lambda_{2a}(x)=-x$ for all $x\in B$. Recall that $2a\in \Soc_2(B)$. Therefore, $-2a=\lambda_{2a}(a)-a=2a\ast a\in\Soc(B)$, which is a contradiction. Hence, either $\lambda_a$ or $\lambda_{3a}$ sends $x$ to $-x$. We have that $\{3a+b,4a+b\}$ is a $\Z$-basis with $3a+b\notin\Soc(B)$, $4a+b\in\Soc(B)$ and $\lambda_{3a+b}=\lambda_{3a}$. We can suppose without loss of generality that $\lambda_a(x)=-x$ for all $x\in B$. %

Let $x=\alpha a+\beta b\in B$. Since $b\in\Soc(B)$, we obtain that $x=(\beta b)(\alpha a)$. Therefore, $\lambda_x=\lambda_{\alpha a}$. There exists $q\in \Z$ and $r\in\{0,1,2,3\}$ such that $\alpha=4q+r$. Hence, $\lambda_{\alpha a}=\lambda_{4qa}\circ\lambda_{ra}=\lambda_{ra}$. On the other hand, $3a+\Soc(B)=(a+\Soc(B))+(2a+\Soc(B))=(a+\Soc(B))(2a+\Soc(B))$. We have that $\lambda_{3a}=\lambda_a\circ\lambda_{2a}$. Therefore,
\begin{align*}
  \lambda_x&=
  \begin{cases}
    \id&\text{if $\alpha\equiv 0\pmod 4$},\\
    \lambda_a&\text{if $\alpha\equiv 1\pmod{4}$},\\
    \lambda_{2a}&\text{if $\alpha\equiv 2\pmod{4}$},\\
    \lambda_a\circ\lambda_{2a}&\text{if $\alpha\equiv 3\pmod{4}$}
  \end{cases}\\
  &=\lambda_a^{\alpha}\circ\lambda_{2a}^{\alpha(\alpha-1)/2}=(-1)^{\alpha}\lambda_{2a}^{\alpha(\alpha-1)/2}.
\end{align*}
The last equality follows since $\lambda_a$ and $\lambda_{2a}$ have order $2$. 

Consider the group isomorphism of $\Z\oplus\Z$ given by $\alpha a+\beta b\mapsto (\alpha,\beta)$. It induces a skew brace structure in $\Z\oplus\Z$, which is isomorphic to $B$, given by, $x\cdot y=x+(-1)^{m_1(x)}A^{m_2(x)}y$, $m_i\colon \Z\oplus \Z\rightarrow \Z_2$, $m_1(x_1,x_2)=x_1+2\Z$, $m_2(x_1,x_2)=x_1(x_1-1)/2+2\Z$ and $A$ is the matrix of $\GL_2(\Z)$ of order $2$ such that $\lambda_{2a}=A$ in the $\Z$-basis $\{(1,0),(0,1)\}$. Therefore, $B^{22(2)}_{A}$ is a skew brace isomorphic to~$B$.\qedhere
\end{proof}

\begin{lemma}\label{lemma-m2-22(1)-iso}
Let $m_2\colon \Z\oplus\Z\rightarrow\Z_2$ be given by $m_2(x_1,x_2)=x_1(x_1-1)/2+2\Z$ and consider $P=(p_{ij})\in\GL_2(\Z)$. Then $m_2(x)=m_2(Px)$ for all $x\in \Z\oplus\Z$ if and only if $p_{11}\equiv 1\pmod{4}$ and $p_{12}\equiv 0\pmod{4}$.
\end{lemma}
\begin{proof}
Suppose that $m_2(x)=m_2(Px)$ for all $x\in\Z\oplus\Z$. Then
\begin{align*}
0+2\Z&=m_2(0,\alpha)=m_2(P(0,\alpha))=m_2(p_{12}\alpha,p_{22}\alpha),\\
0+2\Z&=m_2(1,0)=m_2(P(1,0))=m_2(p_{11},p_{12}),\\
1+2\Z&=m_2(2,0)=m_2(P(2,0))=m_2(2p_{11},2p_{12}).
\end{align*}
Therefore, $p_{12}\alpha\equiv 0\pmod{4}$ or $p_{12}\alpha\equiv 1\pmod{4}$  for all $\alpha\in\Z$, this happens if and only if $p_{12}\equiv 0\pmod 4$. Moreover, either $p_{11} \equiv 0\pmod{4}$ or $p_{11}\equiv 1\pmod 4$, and either $2p_{11}\equiv 2\pmod{4}$ or $2p_{11}\equiv 3\pmod 4$. It follows that $p_{11}\equiv 1\pmod 4$.

Now, suppose that $p_{11}\equiv 1\pmod 4$ and $p_{12}\equiv 0\pmod 4$ and take $x\in\Z\oplus\Z$. Then
 \begin{align*}
   m_2(Px)&=\frac{(p_{11}x_1+p_{12}x_2)(p_{11}x_1+p_{12}x_2-1)}{2}+2\Z\\&=
   \begin{cases}
     \frac{p_{11}x_1+p_{12}x_2}{2}+2\Z&\text{if $x_1$ is even},\\
\frac{p_{11}x_1+p_{12}x_2-1}{2}+2\Z&\text{if $x_1$ is odd},     
\end{cases}\\
      &=\begin{cases}
     \frac{p_{11}x_1}{2}+\frac{p_{12}}{2}x_2+2\Z&\text{if $x_1$ is even},\\
\frac{p_{11}x_1-1}{2}+\frac{p_{12}}{2}x_2+2\Z&\text{if $x_1$ is odd},    
\end{cases}\\
      &=\begin{cases}
\frac{x_1}{2}+2\Z&\text{if $x_1$ is even},\\
\frac{x_1-1}{2}+2\Z&\text{if $x_1$ is odd},     
\end{cases}
   \\&=m_2(x).\qedhere
\end{align*}
\end{proof}

\begin{prop}
A complete list of representatives of the isomorphism classes of skew braces of the form $B_A^{22(2)}$ is obtained by letting $A$ range over the following matrices:
 \[
\begin{bmatrix}
1 & 0 \\ 0 & -1
\end{bmatrix},
\quad \begin{bmatrix}
1 & 0 \\ 1 & -1
\end{bmatrix},
\quad \begin{bmatrix}
1 & 4 \\ 0 & -1
\end{bmatrix}.
\]
\end{prop}
\begin{proof}
For $i\in\{1,2\}$, define $m_i\colon\Z\oplus \Z\rightarrow \Z_2$ given by $m_1(x_1,x_2)=x_1+2\Z$, $m_2(x_1,x_2)=x_1(x_1-1)/2+2\Z$. Consider $P\in\GL_2(\Z)$ and suppose that $m_1(x)+m_2(x)=m_1(Px)$ for all $x\in \Z\oplus\Z$. Then
\[1+2\Z=m_1(2,0)+m_2(2,0)=m_1(2p_{11},2p_{21})=2p_{11}+2\Z=0+2\Z.\]
We obtain a contradiction. Thus, by Lemma~\ref{lemma-skb-2-gen-comm-lambda-iso}, $B_{A_1}^{22(2)}\cong B_{A_2}^{22(2)}$ for two matrices $A_1$, $A_2\in\GL_2(\Z)$ if and only if there exists $P=(p_{ij})\in\GL_2(\Z)$ such that $PA_1P^{-1}=A_2$ and $m_i(x)=m_i(Px)$ for all $x\in\Z\oplus\Z$ and $i=1,2$. As in Proposition~\ref{prop-mat-Zt-skb-triv}, $m_1(x)=m_1(Px)$ for all $x\in \Z\oplus\Z$ if and only if $p_{11}$ is odd and $p_{12}$ is even. By Lemma~\ref{lemma-m2-22(1)-iso}, $m_2(x)=m_2(Px)$ for all $x\in\Z\oplus\Z$ if and only if $p_{11}\equiv 1\pmod 4$ and $p_{12}\equiv 0\pmod 4$. In conclusion, by Lemma~\ref{lemma-skb-2-gen-comm-lambda-iso}, $B_{A_1}^{22(2)}\cong B_{A_2}^{22(2)}$ if and only if there exists $P=(p_{ij})\in\GL_2(\Z)$ such that $PA_1P^{-1}=A_2$, $p_{11}\equiv 1\pmod 4$ and $p_{12}\equiv 0\pmod 4$. By Proposition~\ref{prop-mat-Z2Z2-skb-non-triv}, $A_1$ and $A_2$ are matrices of order $2$ that also satisfy the same congruence relations. By Proposition~\ref{prop-conj-class-elm-ord-2-3-Ht}, the result follows.\qedhere
\end{proof}

\section{Proof of Theorem~\ref{teo-A} (dihedral case)}\label{sec-dih}

Let us suppose that $B$ is a skew brace whose additive group is free abelian of rank two, the socle has finite index and $(B/{\Soc(B)},\cdot)$ is a non-abelian group. By Proposition~\ref{prop-finite-subgrps-gl2Z}, the possible groups are $D_6$, $D_8$ and $D_{12}$. Moreover, $(B/{\Soc(B)},+)$ is abelian of rank at most~$2$. Hence, using the \texttt{YangBaxter} package \cite{VendraminKonovalov25-YangBaxter-0.10.7} for \textsf{GAP} \cite{GAP4-16-1}, we obtain Table~\ref{tab-dihedral-quo-possibility}, where we have all the possibilities for $B/{\Soc(B)}$ (see also \cite[Theorem]{AcriBonatto20-commalg-pq}, \cite[Theorem~3.1]{Bachiller15}). Here the symbol \texttt{S($m$, $n$)} denotes \texttt{SmallSkewbrace($m$, $n$)} in that library.

\begin{table}[ht]
    \centering
    \caption{Possible skew brace structures for $B/{\Soc(B)}$ when $(B, {+})$ is abelian of rank at most~$2$ and the multiplicative group is dihedral}
    \label{tab-dihedral-quo-possibility}
    \begin{tabular}{c|c|c|c}
$(B/{\Soc(B)},+)$ & $(B/{\Soc(B)},\cdot)$ & $\lvert\Soc_2(B)/{\Soc(B)}\rvert$ &\texttt{IdSkewbrace} \\\hline
$C_6$ & $D_6$ & $3$ & \texttt{S(6, 5)}  \\\hline
$C_8$ & $D_8$ & $4$ & \texttt{S(8, 2)}\\\hline
$C_4\times C_2$ & $D_8$ & $1$ & \texttt{S(8, 18)}\\\cline{3-4}
 &  & $2$ & \texttt{S(8, 17)} \\
  &  &  & \texttt{S(8, 19)} \\\cline{3-4}
 &  & $4$  & \texttt{S(8, 12)}\\
  &  &  & \texttt{S(8, 13)}\\\hline
$C_{12}$ & $D_{12}$ & $3$  & \texttt{S(12, 15)}\\\cline{3-4}
 &  & $6$ & \texttt{S(12, 12)}\\\hline
$C_6\times C_2$ & $D_{12}$ & $6$ & \texttt{S(12, 36)}\\\hline
    \end{tabular}
\end{table}

\begin{prop}
Let $B$ be a skew brace whose additive group is a free abelian group of rank two. Then it is impossible for $(B/{\Soc(B)},{+})$ to be cyclic and $(B/{\Soc(B)},{\cdot})$ to be dihedral.
\end{prop}
\begin{proof}
Denote $t=|B/{\Soc(B)}|$ and $r=|{\Soc_2(B)}/{\Soc(B)}|$. By Lemma~\ref{lemma-cyc-quo-Z-bas}, there exists a $\Z$-basis $\{a,b\}$ such that $a\notin \Soc(B)$ and $b\in\Soc(B)$. Then $\Soc(B)=\langle ta\rangle_+\oplus\langle b\rangle_+$. There exists $x\in \Soc_2(B)$ such that $\lambda_x$ has order $r$. Consider a matrix $A=(a_{ij})\in\GL_2(\Z)$ of order $r$ such that $\lambda_x=A$ in the $\Z$-basis $\{a,b\}$. Then
\begin{align*}
\lambda_x(a)-a&=(a_{11}-1)a+a_{21}b\in\Soc(B)=\langle ta\rangle_+\oplus\langle b\rangle_+.\\
\lambda_x(b)-b&=a_{12}a+(a_{22}-1)b\in\Soc(B)=\langle ta\rangle_+\oplus\langle b\rangle_+.
\end{align*}
Therefore, $a_{11}\equiv 1\pmod t$ and $a_{12}\equiv 0\pmod t$.

Looking at Table~\ref{tab-dihedral-quo-possibility}, we have four possibilities: 
\[(t,r)\in\{(6,3), (8,4), (12,3), (12,6)\}.\]

Suppose that $t=6$ and $r=3$. By Proposition~\ref{prop-finite-elm-gl2Z},
 \[A=\begin{bmatrix}
n & u \\ v & -(1+n)
\end{bmatrix}\]
with $n$, $u$, $v\in\Z$, $n^2+n+uv=-1$. Then $n\equiv 1\pmod 6$ and $u\equiv 0\pmod 6$, therefore, $-1=n^2+n+uv\equiv 2\pmod 6$, a contradiction.

Suppose that $t=8$ and $r=4$. By Proposition~\ref{prop-finite-elm-gl2Z},
\[A=
  \begin{bmatrix}
    k&s\\
    p&-k
  \end{bmatrix}
\]
with $k^2+ps=-1$, $k\equiv 1\pmod{8}$ and $s\equiv 0\pmod{8}$. Hence $-1=k^2+ps\equiv 1\pmod{8}$, a contradiction.

Suppose that $t=12$ and $r=3$. By Proposition~\ref{prop-finite-elm-gl2Z},
\[A=
  \begin{bmatrix}
    n&u\\
    v&-(1+n)
  \end{bmatrix}\]
with $n$, $u$, $v\in \Z$, $n^2+n+uv=-1$. Then $n\equiv 1\pmod{12}$, $u\equiv 0\pmod{12}$ and so $-1=n^2+n+uv\equiv 2\pmod{12}$, a contradiction.

Finally, suppose that $t=12$ and $r=6$. By Proposition~\ref{prop-finite-elm-gl2Z},
\[A=
  \begin{bmatrix}
    n&u\\
    v&1-n
  \end{bmatrix}
\]
with $n$, $u$, $v\in \Z$, $n^2-n+uv=-1$. Then $n\equiv 1\pmod{12}$, $u\equiv 0\pmod{12}$ and so $-1=n^2-n+uv\equiv 0\pmod{12}$, a contradiction.
\end{proof}

\begin{lemma}\label{lemma-C4C2-quo-Z-bas}
  Let $G = \Z\oplus \Z$, let $H$ be a proper subgroup of $G$, and let $f\colon G/H\rightarrow\Z_4\times \Z_2$ be a group isomorphism. For each of the following choices of $(\mathcal{A}, d)$,
  \begin{enumerate}
  \item $\mathcal{A}=\{(1+4\Z,0+2\Z), (1+4\Z,1+2\Z)\}$ or $\mathcal{A}=\{(3+4\Z,0+2\Z),(3+4\Z,1+2\Z)\}$, and
  \item $d=(0+4\Z,1+2\Z)$ or $d=(2+4\Z,1+2\Z)$,
  \end{enumerate}
  there exists a $\Z$-basis $\{a,b\}$ of $G$ such that $f(a+H)\in \mathcal{A}$ and $f(b+H)=d$.
\end{lemma}
\begin{proof}
First let us prove that there exists a $\Z$-basis $\{a,b\}$ such that $a+H$ and $b+H$ have order $4$ and $2$, respectively. Consider a $\Z$-basis $\{a,b\}$ of $G$. We have that $G/H=\langle a+H,b+H\rangle$. Hence, either $a+H$ or $b+H$ has order $4$. Suppose that $a+H$ has order $4$. If $b+H$ has order $2$ we are done, so let us suppose that $b+H$ has order $4$. Since $a+H$ and $b+H$ have order $4$, we have that $2(a+H)=2(b+H)$. Hence, \[2((a+b)+H)=2(a+H)+2(b+H)=4(a+H)=0+H.\]
If $(a+b)+H=0+H$, then $a+H=-(b+H)$, which means that $G/H$ is cyclic. Therefore, $(a+b)+H$ has order $2$. In this case, we can consider the $\Z$-basis $\{a,a+b\}$. In conclusion, there exists a $\Z$-basis $\{a,b\}$ such that $a+H$ and $b+H$ have order $4$ and $2$, respectively. Therefore,
\begin{align*}
  f(a+H)&\in\{(1+4\Z,0+2\Z),(1+4\Z,1+2\Z),\\
  &\qquad\qquad(3+4\Z,0+2\Z),(3+4\Z,1+2\Z)\},\\ f(b+H)&\in\{(0+4\Z,1+2\Z),(2+4\Z,1+2\Z)\}.
\end{align*}
To prove that all combinations of values of $f(a+H)$, $f(b+H)$ given in the statement are possible, we consider the following basis transformations:
\begin{enumerate}
\item %
  If $f(b+H)=(0+4\Z,1+2\Z)$, then
  \begin{align*}
    f((2a+b)+H)&=2f(a+H)+f(b+H)\\&=(2+4\Z,0+2\Z)+(0+4\Z,1+2\Z)\\&=(2+4\Z,1+2\Z).
  \end{align*}
  Hence, we can consider a new $\Z$-basis $\{a,b'\}=\{a,2a+b\}$ such that $f(b'+H)=({2+4\Z},1+2\Z)$. Similarly if $f(b+H)=(2+4\Z,1+2\Z)$ we can construct a new $\Z$-basis $\{a,b'\}=\{a, 2a+b\}$ such that $f(b'+H)=(0+4\Z,1+2\Z)$.
\item %
  If $f(b+H)=(2+4\Z,1+2\Z)$ and $f(a+H)\in\{(1+4\Z,0+2\Z),(1+4\Z,1+2\Z)\}$, then
  \begin{align*}
    f((a+b)+H)&=f(a+H)+f(b+H)\\&=f(a+H)+(2+4\Z,1+2\Z)\\&\in\{(3+4\Z,0+2\Z),(3+4\Z,1+2\Z)\}.
  \end{align*}
  Hence, we can consider a new $\Z$-basis $\{a',b\}=\{a+b, b\}$ such that $f({a'+H})\in\{(3+4\Z,0+2\Z),(3+4\Z,1+2\Z)\}$. Similarly, if $f(a+H)\in\{(3+4\Z,0+2\Z), (3+4\Z, 1+2\Z)\}$ and $f(b+H)=(2+4\Z,1+2\Z)$, we can construct a new $\Z$-basis $\{a',b\}=\{a+b,b\}$ such that $f(a'+H)\in\{(1+4\Z,0+2\Z),(1+4\Z,1+2\Z)\}$.
\end{enumerate}
By combining these two basis transformations, we obtain bases satisfying each of the four cases in the statement.
\end{proof}

\begin{lemma}\label{lemma-C6C2-quo-Z-bas}
Let $G = \Z\oplus \Z$ and consider a proper subgroup $H$ of $G$ such that $G/H\cong C_6\times C_2$. Then there exists a $\Z$-basis $\{a,b\}$ of $G$ such that $a+H$ has order $6$ and $b+H$ has order $2$.
\end{lemma}
\begin{proof}
Consider a $\Z$-basis $\{a,b\}$ of $G$. We have that $G/H=\langle a+H,b+H\rangle$. Either $a+H$ or $b+H$ has order $6$, otherwise, the orders would be either $2$ or $3$, and they would not generate a group of type $C_6\times C_2$. Suppose that $a+H$ has order $6$. Note that $\langle a+H\rangle$ contains all the elements of order $3$ of $G/H$. We have that the order of $b+H$ is either $2$ or $6$. If $b+H$ has order $2$ we are done, so let us suppose that $b+H$ has order $6$. Since $a+H$ and $b+H$ have order $6$, we have that either
\[2(a+H)=2(b+H)\text{ or }2(a+H)=4(b+H).\]
Suppose that $2(a+H)=2(b+H)$. Then
\[2((2a+b)+H)=4(a+H)+2(b+H)=6(a+H)=0+H.\]
If $(2a+b)+H=0+H$, then $2a+H=-(b+H)$ has order $6$, which is not possible. Therefore, $2a+b+H$ has order $2$. In this case, we can consider the $\Z$-basis $\{a,2a+b\}$. If $2(a+H)=4(b+H)$ we can work analogously with $a+b$ instead of $2a+b$.%
\end{proof}

\begin{prop}
Let $B$ be a skew brace whose additive group is a free abelian group of rank two. Then it is not possible for $B/{\Soc(B)}$ to be isomorphic to \texttt{S(8,12)}, \texttt{S(8,13)}, or \texttt{S(12,36)}.
\end{prop}
\begin{proof}
First suppose that $(B/{\Soc(B)},+)\cong C_4\times C_2$. By Lemma~\ref{lemma-C4C2-quo-Z-bas}, there exists a $\Z$-basis $\{a,b\}$ of $(B,+)$ such that $a+\Soc(B)$ and $b+\Soc(B)$ have orders $4$ and $2$, respectively. Therefore, $\Soc(B)=\langle 4a\rangle_+\oplus\langle 2b\rangle_+$.

We can see in Table~\ref{tab-dihedral-quo-possibility} that $\lvert\Soc_2(B)/{\Soc(B)}\rvert=4$. Thus, there exists $x\in B$ such that $\lambda_x$ has order $4$. Hence, by Proposition~\ref{prop-finite-elm-gl2Z},
 \[\lambda_x=\begin{bmatrix}
k & s \\ p & -k
\end{bmatrix}\]
with $k$, $s$, $p\in\Z$, $k^2+ps=-1$, in the $\Z$-basis $\{a,b\}$. Consequently,
\begin{align*}
\lambda_x(a)-a&=(k-1)a+pb\in\Soc(B)=\langle 4a\rangle_+\oplus\langle 2b\rangle_+.\\
\lambda_x(b)-b&=sa+(-k-1)b\in\Soc(B)=\langle 4a\rangle_+\oplus\langle 2b\rangle_+.
\end{align*}
Therefore, $k\equiv 1\pmod 4$ and $s\equiv 0\pmod 4$ and $-1=k^2+ps\equiv 1\pmod 4$. This is a contradiction. 

Suppose now that $(B/{\Soc(B)}, {+})\cong C_6\times C_2$. By Lemma~\ref{lemma-C6C2-quo-Z-bas}, there exists a $\Z$-basis $\{a,b\}$ of $(B, {+})$ such that $a+\Soc(B)$ and $b+\Soc(B)$ have orders~$6$ and~$2$, respectively. Therefore, $\Soc(B)=\langle 6a\rangle_{+}\oplus\langle 2b\rangle_{+}$.

We can see in Table~\ref{tab-dihedral-quo-possibility} that $\lvert\Soc_2(B)/{\Soc(B)}\rvert=6$. Thus, there exists $x\in B$ such that $\lambda_x$ has order~$6$. Hence, by Proposition~\ref{prop-finite-elm-gl2Z},
\[\lambda_x=
  \begin{bmatrix}
    n&u\\
    v&1-n
  \end{bmatrix},
\]
with $n$, $u$, $v\in\Z$, $n^2-n+uv=-1$, in the $\Z$-basis $\{a,b\}$. Consequently,
\begin{align*}
  \lambda_x(a)-a&=(n-1)a+vb\in\Soc(B)=\langle 6a\rangle_{+}\oplus\langle 2b\rangle_{+},\\
  \lambda_x(b)-b&=ua-nb\in\Soc(B)=\langle 6a\rangle\oplus \langle 2b\rangle_{+}.
\end{align*}
Therefore, $n\equiv 1\pmod{6}$ and $u\equiv 0\pmod{6}$, but $-1=n^2-n+uv\equiv 0\pmod{6}$, a contradiction.%
\end{proof}

We are left with three possibilities. Using \cite[Theorem~3.1]{Bachiller15} and identifying the elements of $\Z_m$ with their representatives in $\Z$, we have:
\begin{itemize}
\item \texttt{S(8, 18)}: $(B,+)=\Z_4\oplus\Z_2$ and
 \begin{equation}\tag{S18}\label{eq-S8-18}
\begin{bmatrix}
z_1+2x_1 \\ y_1
\end{bmatrix}\cdot \begin{bmatrix}
z_2+2x_2 \\ y_2
\end{bmatrix} = \begin{bmatrix}
z_1+2x_1+2z_1y_2+2(y_1+x_1z_1)z_2+z_2+2x_2 \\ y_1+y_2+(x_1+y_1+z_1+y_1z_1)z_2 \end{bmatrix}. 
\end{equation}

\item \texttt{S(8, 17)}: $(B,+)=\Z_4\oplus\Z_2$ and
 \begin{equation}\tag{S17}\label{eq-S8-17}
\begin{bmatrix}
x_1 \\ y_1
\end{bmatrix}\cdot \begin{bmatrix}
x_2 \\ y_2
\end{bmatrix} = \begin{bmatrix}
x_1 +x_2+2(x_1+y_1)y_2+2x_1x_2 \\ y_1+y_2
\end{bmatrix}.
\end{equation}
\item \texttt{S(8, 19)}: $(B,+)=\Z_4\oplus\Z_2$ and
 \begin{equation}\tag{S19}\label{eq-S8-19}
\begin{bmatrix}
x_1 \\ y_1
\end{bmatrix}\cdot \begin{bmatrix}
x_2 \\ y_2
\end{bmatrix} = \begin{bmatrix}
x_1+x_2+2x_1x_2\\ y_1+y_2+x_2\displaystyle\sum_{i=1}^{x_1-1}i 
\end{bmatrix}. 
\end{equation}
\end{itemize}

We will write the elements of these skew braces in horizontal form instead of in vertical form.

\begin{lemma}\label{lemma-S8-17}
Let $B$ be a skew brace isomorphic to \texttt{S(8, 17)}. Consider $a$, $b\in B$ such that $(B,+)=\langle a\rangle_+\oplus\langle b\rangle_+$, $4a=2b=0$. Then $b^2=2a$, $b^4=1$ and $ba\in\{a+b,3a+b\}$.
\end{lemma}
\begin{proof}
Let $f\colon B\rightarrow \texttt{S(8, 17)}$ be a skew brace isomorphism. By hypothesis and by Lemma~\ref{lemma-C4C2-quo-Z-bas},
\begin{align*}
  f(a)&\in\{(1+4\Z,0+2\Z),(1+4\Z,1+2\Z),\\&\qquad(3+4\Z,0+2\Z),(3+4\Z,1+2\Z)\},\\f(b)&\in\{(0+4\Z,1+2\Z),(2+4\Z,1+2\Z)\}.
\end{align*}
Using Equation~\eqref{eq-S8-17}%
, we have that
\[
  f(b^2)=f(b)^2=(2+4\Z,0+2\Z)=2f(a)=f(2a).
\]
Hence, $b^2=2a$. Since $(B,\cdot)\cong D_8$, all elements have multiplicative order either $1$, $2$ or $4$, hence, $b^4=1$.

On the other hand, we know that \texttt{S(8,17)} has a socle of order $2$. Hence, $(\Soc(B),\cdot)$ is a normal subgroup of $D_8$ whose order is $2$. There is only one possibility, $\langle b^2\rangle_\bullet$, since $b$ has multiplicative order $4$. Therefore, the elements of $\langle b\rangle_\bullet$ are \[1=0,\quad b=b,\quad b^2=2a,\quad b^3=b^2b=b^2+b=2a+b.\]
Therefore, $a$ is an element of order $2$ of $(B, {\cdot})$ not contained in $\langle b\rangle_\bullet$. Thus, $(B,\cdot)=[\langle b\rangle_\bullet]\langle a\rangle_\bullet$. Therefore,
\[B=\{0,a,2a,3a,b,a+b,2a+b,3a+b\}=\{1,b,b^2,b^3,a,ba,b^2a,b^3a\}.\]
By the previous computations and $3a=2a+a=b^2+a=b^2a$, we have that $ba\in \{ba,b^3a\}=\{a+b,3a+b\}$.%
\end{proof}

\begin{prop}
Let $B$ be a skew brace whose additive group is a free abelian group of rank two. Then it is not possible for $B/{\Soc(B)}$ to be isomorphic to \texttt{S(8,17)}.
\end{prop}
\begin{proof}
Suppose that $B/{\Soc(B)}$ is isomorphic to \texttt{S(8,17)}.  By Lemma~\ref{lemma-C4C2-quo-Z-bas}, there exists a $\Z$-basis $\{a,b\}$ of $(B,+)$ such that $a+\Soc(B)$ and $b+\Soc(B)$ have orders $4$ and $2$, respectively. Therefore, $\Soc(B)=\langle 4a\rangle_+\oplus\langle 2b\rangle_+$. By Lemma~\ref{lemma-S8-17}, $b^2-2a\in\Soc(B)$, $b+\Soc(B)$ has multiplicative order $4$ and either $ba-(a+b)\in\Soc(B)$ or $ba-(3a+b)\in\Soc(B)$. Therefore, $\lambda_b$ has order $4$ and, by Proposition~\ref{prop-finite-elm-gl2Z},
 \[\lambda_b=\begin{bmatrix}
k & s \\ p & -k
\end{bmatrix}\]
with $k$, $s$, $p\in\Z$, $k^2+ps=-1$, in the $\Z$-basis $\{a,b\}$.
Hence,
\begin{align*}
b^2-2a&=b+\lambda_b(b)-2a=b+sa-kb-2a=(s-2)a+(1-k)b.\\
ba-(a+b)&=b+\lambda_b(a)-a-b=ka+pb-a=(k-1)a+pb.\\
ba-(3a+b)&=b+\lambda_b(a)-3a-b=ka+pb-3a=(k-3)a+pb.
\end{align*}
Therefore, $(s-2)a+(1-k)b$ and either $(k-1)a+pb$ or $(k-3)a+pb$ are in $\Soc(B)=\langle 4a\rangle_+\oplus\langle 2b\rangle_+$. Thus $s\equiv 2\pmod 4$, $k\equiv 1 \pmod 2$ and $p\equiv 0\pmod 2$. Hence, $-1=k^2+ps\equiv 1\pmod 4$, a contradiction.%
\end{proof}

\begin{prop}
Let $B$ be a skew brace whose additive group is a free abelian group of rank two. Then it is not possible for $B/{\Soc(B)}$ to be isomorphic to \texttt{S(8,19)}.
\end{prop}
\begin{proof}
Let $S=\Soc(B)$ and let $f\colon B/S\rightarrow \texttt{S(8, 19)}$ be a skew brace isomorphism. By Lemma~\ref{lemma-C4C2-quo-Z-bas}, there exists a $\Z$-basis $\{a,b\}$ of $(B,+)$ such that $f(a+S)\in \{(3+4\Z,0+2\Z),(3+4\Z,1+2\Z)\}$ and $f(b+S)=({2+4\Z},1+2\Z)$. Note that $S=\langle 4a\rangle_+\oplus\langle 2b\rangle_+$. By Equation~\eqref{eq-S8-19}, we have that 
\begin{align*}
  f(ab+S)&=f(a+S)f(b+S)=f(a+S)+f(b+S)=f(a+b+S),\\ f(a+S)^2&=(0+4\Z,1+2\Z).
\end{align*}
Hence, $ab+S=(a+b)+S$ and $a+S$ has order $4$. Therefore, $\lambda_a$ has order $4$ and, by Proposition~\ref{prop-finite-elm-gl2Z},
 \[\lambda_a=\begin{bmatrix}
k & s \\ p & -k
\end{bmatrix}\]
with $k$, $s$, $p\in\Z$, $k^2+ps=-1$ in the $\Z$-basis $\{a,b\}$.
Hence,
\[ab-(a+b)=a+\lambda_a(b)-a-b=sa-kb-b=sa+(-k-1)b.\]
It follows that $sa+(-k-1)b\in S=\langle 4a\rangle_+\oplus\langle 2b\rangle_+$. Thus $s\equiv 0\pmod 4$ and $k\equiv 1\pmod 2$. Consequently, $-1=k^2+ps\equiv 1\pmod 4$, a contradiction.%
\end{proof}

\begin{lemma}\label{lemma-skb-2-gen-dihedral}
Let $(B,+)$ be a group, $\lambda$, $\mu\in\Aut(B,+)$ with finite orders $t$ and $2$, respectively, and $\mu\circ\lambda\circ\mu=\lambda^{-1}$. Consider two additive group homomorphisms $m_1\colon B\rightarrow\Z_t$, $m_2\colon B\rightarrow \Z_2$ and
\[x\cdot y=x+(\lambda^{m_1(x)}\circ\mu^{m_2(x)})(y)\quad\text{for all $x$, $y\in B$}.\]
Then $(B,+,\cdot)$ is a skew brace if and only if 
\[m_1(xy)=m_1(x)+(-1)^{m_2(x)}m_1(y),\; m_2(xy)=m_2(x)+m_2(y)\text{ for all }x,y\in B.\]
\end{lemma}
\begin{proof}
  By Lemma~\ref{lemma-lambda}, $(B, {+}, {\cdot})$ is a skew brace if and only if \[\lambda^{m_1(xy)}\circ \mu^{m_2(xy)}=(\lambda^{m_1(x)}\circ\mu^{m_2(x)})\circ(\lambda^{m_1(y)}\circ\mu^{m_2(y)}).\]
  The right hand side of this equality coincides with $\lambda^{m_1(x)+(-1)^{m_2(x)}m_1(y)}\circ\mu^{m_2(x)+m_2(y)}$. Taking into account that $\lambda$ and $\mu$ generate a dihedral group of order~$2t$ and that if $\lambda^a\circ\mu^b=\lambda^c\circ \mu^d$, then $a\equiv c\pmod{t}$ and $b\equiv d\pmod{2}$, the result holds.
\end{proof}

\begin{lemma}\label{lemma-S18-m}
Consider $m_1\colon \Z\oplus\Z\rightarrow \Z_4$, $m_2\colon \Z\oplus\Z\rightarrow \Z_2$ given by
\[m_1(x_1,x_2)=(-1)^{x_2}x_1+4\Z,\quad m_2(x_1,x_2)=\frac{(x_1-1)(x_1-2x_2)}{2}+2\Z.\]
Then
\[m_1(4k+r,2l+s)=m_1(r,s),\quad m_2(4k+r,2l+s)=m_2(r,s)\]
for all $k$, $l$, $r$, $s\in\Z$.
\end{lemma}
\begin{proof}
 \begin{align*}
m_1(4k+r,2l+s)&=(-1)^{2l+s}(4k+r)+4\Z=(-1)^{s}r+4\Z=m_1(r,s).\\
   m_2(4k+r,2l+s)&=\frac{(4k+r -1)(4k+r-4l-2s)}{2}+2\Z\\&=
                   \begin{cases}
                     \frac{4k+r-1}{2}+2\Z&\text{if $r$ is odd,}\\
                     \frac{4k+r-4l-2s}{2}+2\Z&\text{if $r$ is even,}
                   \end{cases}\\
              &=
                \begin{cases}
                  \frac{r-1}{2}+2\Z&\text{if $r$ is odd,}\\
                  \frac{r-2s}{2}+2\Z&\text{if $r$ is even,}
                \end{cases}\\&=m_2(r,s).\qedhere
\end{align*}
\end{proof}
\begin{lemma}
  For every $z\in\Z$, we have that $(-1)^zz\equiv -z\pmod{4}$ and $(-1)^z-1\equiv 2z\pmod{4}$.
\end{lemma}
\begin{proof}
  It is immediate by considering the four cases $z\equiv 0,1,2,3\pmod{4}$.
\end{proof}
\begin{prop}\label{prop-skb-S18}
Let
 \[A=\begin{bmatrix}
k_4 & s_4 \\ p_4 & -k_4
\end{bmatrix},\quad C = \begin{bmatrix}
k_2 & s_2 \\ p_2 & -k_2
\end{bmatrix}\]
with $k_4$, $s_4$, $p_4$, $k_2$, $s_2$, $p_2\in\Z$, $k_4^2+p_4s_4=-1$, $k^2_2+p_2s_2=1$ and $CAC=-A$. Consider $(B_{A,C}^{42},+)=\Z\oplus \Z$, $m_1\colon B_{A,C}^{42}\rightarrow \Z_4$, $m_2\colon B_{A,C}^{42}\rightarrow \Z_2$ given by
\[m_1(x_1,x_2)=(-1)^{x_2}x_1+4\Z,\quad m_2(x_1,x_2)=\frac{(x_1-1)(x_1-2x_2)}{2}+2\Z.\]
Define
\[x\cdot y = x+ A^{m_1(x)}C^{m_2(x)}y\quad\text{for all $x$, $y\in \Z^2$}.\]
Then $(B_{A,C}^{42},+,\cdot)$ is a skew brace if and only if
\[k_4\equiv 1\pmod{4},\; s_4\equiv 2\pmod{4},\;k_2\equiv 3\pmod{4},\;s_2\equiv 0\pmod 4\]
and $p_4$ and $p_2$ are odd.
\end{prop}
\begin{proof}
Suppose that it is a skew brace, let $x=(1,0)$ and $y=(0,1)$. Then
\[x^2=(1+k_4,p_4),\; xy=(1+s_4,-k_4),\; yx=(k_2,1+p_2),\; y^2=(s_2,1-k_2).\]
By Lemma~\ref{lemma-skb-2-gen-dihedral},
\begin{align}
2+4\Z&=m_1(x)+(-1)^{m_2(x)}m_1(x)=m_1(x^2)=(-1)^{p_4}(1+k_4)+4\Z.\label{eq-dih-1}\\
1+4\Z&=m_1(x)+(-1)^{m_2(x)}m_1(y)=m_1(xy)=(-1)^{-k_4}(1+s_4)+4\Z.\label{eq-dih-2}\\
0+4\Z&=m_1(y)+(-1)^{m_2(y)}m_1(y)=m_1(y^2)=(-1)^{1-k_2}s_2+4\Z.\label{eq-dih-3}\\
0+2\Z&=m_2(x)+m_2(x)=m_2(x^2)= \frac{k_4(1+k_4-2p_4)}{2}+2\Z.\label{eq-dih-4}\\
-1+4\Z&=m_1(y)+(-1)^{m_2(y)}m_1(x)=m_1(yx)=(-1)^{1+p_2}k_2+4\Z.\label{eq-dih-5}\\
  1+2\Z&=m_2(y)+m_2(x)=m_2(yx)=\frac{(k_2-1)(k_2-2p_2-2)}{2}+2\Z.\label{eq-dih-6}
\end{align}
From Equation~\eqref{eq-dih-1} we conclude that $k_4\equiv 1 \pmod 4$. Then Equation~\eqref{eq-dih-2} implies that $1+4\Z=(-1)^{-k_4}(1+s_4)+4\Z\equiv s_4-1+4\Z$, hence, $s_4\equiv 2\pmod 4$. Equation~\eqref{eq-dih-3} gives us $s_2\equiv 0\pmod 4$. Equation~\eqref{eq-dih-4} and the fact that $k_4$ and $(k_4+1)/2$ are odd imply that
\[0+2\Z=k_4((1+k_4-2p_4)/2)+2\Z=(1+k_4)/2-p_4+2\Z=1-p_4+2\Z,\]
hence, $p_4$ is odd. From Equation~\eqref{eq-dih-5} we have that $k_2$ is odd, and using that fact in Equation~\eqref{eq-dih-6} we obtain that $1\equiv (k_2-1)/2\pmod 2$, which means that $k_2\equiv 3\pmod 4$. Returning to Equation~\eqref{eq-dih-5}, we now have, $-1\equiv (-1)^{2+p_2}\pmod 4$, hence, $p_2$ must be odd. 

Now, suppose that
\begin{align*}
  k_4&\equiv 1\pmod 4,& s_4&\equiv 2\pmod 4,\\
  k_2&\equiv 3\pmod{4},&s_2&\equiv 0\pmod{4},\\
  p_4&\equiv 1\pmod{2},&p_2&\equiv 1\pmod{2}.
\end{align*}
Let us prove that $m_1(xy)=m_1(x)+(-1)^{m_2(x)}m_1(y)$, $m_2(xy)=m_2(x)+m_2(y)$ for all $x=(x_1,x_2),y=(y_1,y_2)\in B_{A,C}^{42}$. Recall that, by Lemma~\ref{lemma-S18-m}, we can reduce the first and second components of $m_1$ and $m_2$ mod $4$ and $2$, respectively.
\begin{enumerate}
\item $x_1\equiv 0\pmod 4$ and $x_2\equiv 0\pmod 2$. Then $m_1(x)=0+4\Z$, $m_2(x)=0+2\Z$.
 \begin{align*}
m_1(xy)&=m_1(x+y)=m_1(x_1+y_1,x_2+y_2)=m_1(y_1,y_2)\\&
=m_1(x)+(-1)^{m_2(x)}m_1(y).\\
m_2(xy)&=m_2(x+y)=m_2(x_1+y_1,x_2+y_2)=m_2(y_1,y_2)\\&
=m_2(x)+m_2(y).
\end{align*}
\item $x_1\equiv 0\pmod 4$ and $x_2\equiv 1\pmod 2$. Then $m_1(x)=0+4\Z$, $m_2(x)=1+2\Z$.
  \begin{align*}
    m_1(xy)&-m_1(x)-(-1)^{m_2(x)}m_1(y)=m_1(x+Cy)-0+(-1)^{y_2}y_1+4\Z\\
           &=m_1(x_1+k_2y_1+s_2y_2,x_2+p_2y_1-k_2y_2)+(-1)^{y_2}y_1+4\Z\\
           &=(-1)^{1+y_1+y_2}3y_1+(-1)^{y_2}y_1+4\Z\\
           &=(-1)^{y_2}(-1)^{y_1}y_1+(-1)^{y_2}y_1+4\Z\\
           &=(-1)^{y_2}(-y_1)+(-1)^{y_2}y_1=0+4\Z\\
    m_2(xy)&=m_2(x+Cy)=m_2(3y_1,1+y_1+y_2).\\
    \intertext{If $y_1$ is even,}
    m_2(xy)&=\frac{3y_1-2(1+y_1+y_2)}{2}+2\Z=1+\frac{y_1-2y_2}{2}+2\Z\\&=1+\frac{y_1-2y_2}{2}+2\Z=m_2(x)+m_2(y).\\
    \intertext{If $y_1$ is odd,}
    m_2(xy)&=\frac{3y_1-1}{2}+2\Z=y_1+\frac{y_1-1}{2}+2\Z\\&=1+\frac{y_1-1}{2}+2\Z=m_2(x)+m_2(y).
\end{align*}
\item $x_1\equiv 1\pmod 4$. Then $m_1(x)=(-1)^{x_2}+4\Z$, $m_2(x)=0+2\Z$.
 \begin{align*}
   m_1(xy)&-m_1(x)-(-1)^{m_2(x)}m_1(y)\\
   &=m_1(x+(-1)^{x_2}Ay)-(-1)^{x_2}-(-1)^{y_2}y_1+4\Z\\&
   =m_1(x_1+(-1)^{x_2}(k_4y_1+s_4y_2),x_2+(-1)^{x_2}(p_4y_1-k_4y_2))\\
   &\qquad\mbox{}-(-1)^{x_2}-(-1)^{y_2}y_1+4\Z\\&
   =m_1(1+(-1)^{x_2}y_1+2y_2,x_2+y_1+y_2)\\
   &\qquad\mbox{}-(-1)^{x_2}-(-1)^{y_2}y_1+4\Z\\&
   =(-1)^{x_2+y_1+y_2}(1+(-1)^{x_2}y_1+2y_2)-(-1)^{x_2}-(-1)^{y_2}y_1+4\Z\\
          &=(-1)^{x_2+y_1+y_2}+(-1)^{y_1+y_2}y_1+2y_2-(-1)^{x_2}-(-1)^{y_2}y_1+4\Z\\
          &=2x_2+2y_1+2y_2+1+(-1)^{y_2}(-y_1)+2y_2-2x_2-1\\&\qquad\mbox{}-(-1)^{y_2}y_1+4\Z=0+4\Z.\\
\intertext{Now, if $x_2\equiv 0\pmod 2$, then}
   m_2(xy)&=m_2(x+Ay)=m_2(1+y_1+ 2y_2,y_1+y_2).\\
   \intertext{If $y_1$ is even, then}
   m_2(xy)&=\frac{1+y_1+2y_2-1}{2}+2\Z=\frac{y_1+2y_2}{2}+2\Z\\&=\frac{y_1-2y_2}{2}+2\Z=m_2(x)+m_2(y).\\
   \intertext{If $y_1$ is odd, then}
   m_2(xy)&=\frac{1+y_1+2y_2-2(y_1+y_2)}{2}+2\Z=\frac{1-y_1}{2}+2\Z\\&=\frac{y_1-1}{2}+2\Z=m_2(x)+m_2(y).\\
   \intertext{If $x_2\equiv 1\pmod 2$, then}
   m_2(xy)&=m_2(x-Ay)=m_2(1-y_1+ 2y_2,1+y_1+y_2)\\
   \intertext{If $y_1$ is even,}
   m_2(xy)&=\frac{1-y_1+2y_2-1}{2}+2\Z=\frac{-y_1+2y_2}{2}+2\Z\\&=\frac{-y_1+2y_2}{2}+2\Z=\frac{y_1-2y_2}{2}+2\Z=m_2(x)+m_2(y).\\
   \intertext{If $y_1$ is odd,}
   m_2(xy)&=\frac{1-y_1+2y_2-2(y_1+y_2)}{2}+2\Z=\frac{1-3y_1}{2}+2\Z\\&=\frac{1-3y_1}{2}+2\Z=\frac{y_1-1}{2}+2\Z=m_2(x)+m_2(y).
\end{align*}
\item $x_1\equiv 2\pmod 4$ and $x_2\equiv 0\pmod 2$. Then $m_1(x)=2+4\Z$, $m_2(x)=1+2\Z$.
  \begin{align*}
    m_1(xy)&-m_1(x)-(-1)^{m_2(x)}m_1(y)=m_1(x-Cy)-2+(-1)^{y_2}y_1+4\Z\\
           &=m_1(x_1-k_2y_1-s_2y_2,x_2-p_2y_1+k_2y_2)-2-(-1)^{y_2}y_1+4\Z\\
           &=m_1(2+y_1, y_1+y_2)-2+(-1)^{y_2}y_1+4\Z\\
           &=(-1)^{y_1+y_2}(2+y_1)-2+(-1)^{y_2}y_1+4\Z\\
           &=2+(-1)^{y_2}(-1)^{y_1}y_1-2+(-1)^{y_2}y_1+4\Z\\
           &=(-1)^{y_2}(-y_1)+(-1)^{y_2}y_1=0+4\Z.\\
    m_2(xy)&=m_2(x-Cy)=m_2(2+y_1,y_1+y_2)\\
    \intertext{If $y_1$ is even,}
    m_2(xy)&=\frac{2+y_1-2(y_1+y_2)}{2}+2\Z=1+\frac{-y_1-2y_2}{2}+2\Z\\&=1+\frac{y_1-2y_2}{2}+2\Z=m_2(x)+m_2(y).\\
    \intertext{If $y_1$ is odd,}
    m_2(xy)&=\frac{2+y_1-1}{2}+2\Z=1+\frac{y_1-1}{2}+2\Z\\&=1+\frac{y_1-1}{2}+2\Z=m_2(x)+m_2(y).
\end{align*}

\item $x_1\equiv 2\pmod 4$ and $x_2\equiv 1\pmod 2$. In this case, $m_1(x)=2+4\Z$, $m_2(x)=0+2\Z$.
 \begin{align*}
m_1(xy)&=m_1(x-y)=m_1(x_1-y_1,x_2-y_2)=m_1(2-y_1,1-y_2)\\&
=(-1)^{1-y_2}(2-y_1)+4\Z=2+(-1)^{y_2}y_1+4\Z\\&=m_1(x)+(-1)^{m_2(x)}m_1(y).\\
   m_2(xy)&=m_2(2-y_1,1-y_2)\\
   \intertext{If $y_1$ is even,}
   m_2(xy)&=\frac{2-y_1-2(1-y_2)}{2}+2\Z=\frac{-y_1+2y_2}{2}+2\Z\\&=\frac{y_1-2y_2}{2}+2\Z=m_2(x)+m_2(y).\\
   \intertext{If $y_1$ is odd,}
   m_2(xy)&=\frac{2-y_1-1}{2}+2\Z=\frac{1-y_1}{2}+2\Z\\&=\frac{y_1-1}{2}+2\Z=m_2(x)+m_2(y).
\end{align*}
\item $x_1\equiv 3\pmod 4$. In this case, $m_1(x)=3(-1)^{x_2}+4\Z$, $m_2(x)=1+2\Z$. %

  Note that, if we reduce $AC$ mod~$4$, we have
  \[AC\equiv
    \begin{bmatrix}
      1&2\\
      p_4&3
    \end{bmatrix}
    \begin{bmatrix}
      3&0\\
      p_2&1
    \end{bmatrix}\equiv
    \begin{bmatrix}
      1&2\\0&1
    \end{bmatrix}\pmod{4}.
  \]
  Therefore,
  \begin{align*}
    m_1(xy)&-m_1(x)-(-1)^{m_2(x)}m_1(y)\\&=m_1(x-(-1)^{x_2}ACy)-3(-1)^{x_2}+(-1)^{y_2}y_1+4\Z\\
           &=m_1(3-(-1)^{x_2}y_1+2y_2, x_2+y_2)+(-1)^{x_2}+(-1)^{y_2}y_1+4\Z\\
           &=(-1)^{x_2+y_2}(3-(-1)^{x_2}y_1+2y_2)+(-1)^{x_2}+(-1)^{y_2}y_1+4\Z\\
           &=-(-1)^{x_2+y_2}-(-1)^{y_2}y_1+2y_2+2x_2+1+(-1)^{y_2}y_1+4\Z\\
           &=-(2x_2+2y_2+1)+2y_2+2x_2+1+4\Z=0+4\Z.\\
    m_2(xy)&=m_2(3+(-1)^{x_2}y_1+2y_2, x_2+y_2)\\
    \intertext{Suppose that $x_2\equiv 0\pmod{2}$. Then}
    m_2(xy)&=m_2(3-y_1+2y_2,y_2).\\
    \intertext{If $y_1$ is even,}
    m_2(xy)&=\frac{3-y_1+2y_2-1}{2}+2\Z=1+\frac{-y_1+2y_2}{2}-1+2\Z\\&=1+\frac{y_1-2y_2}{2}-1+2\Z=m_2(x)+m_2(y).\\
    \intertext{If $y_1$ is odd,}
    m_2(xy)&=\frac{3-y_1+2y_2-2y_2}{2}+2\Z=\frac{3-y_1}{2}+2\Z\\&=1+\frac{1-y_1}{2}+2\Z=1+\frac{y_1-1}{2}+2\Z=m_2(x)+m_2(y).\\
    \intertext{Suppose now that $x_2\equiv 1\pmod{2}$. Then}
    m_2(xy)&=m_2(3+y_1+2y_2,1+y_2)\\
    \intertext{If $y_1$ is even,}
    m_2(xy)&=\frac{3+y_1+2y_2-1}{2}+2\Z=1+\frac{y_1+2y_2}{2}+2\Z\\&=1+\frac{y_1-2y_2}{2}+2\Z=m_2(x)+m_2(y).\\
    \intertext{If $y_1$ is odd,}
    m_2(xy)&=\frac{3+y_1+2y_2-2(1+y_2)}{2}+2\Z=1+\frac{y_1-1}{2}+2\Z\\&=m_2(x)+m_2(y).
  \end{align*}
\end{enumerate}
Therefore, by Lemma~\ref{lemma-skb-2-gen-dihedral}, $(B_{A,C}^{42},+,\cdot)$ is a skew brace.%
\end{proof}

\begin{prop}
Let $B$ be a skew brace whose additive group is a free abelian group of rank two such that $B/{\Soc(B)}$ is isomorphic to \texttt{S(8,18)}. Then $B$ is isomorphic to $B_{A,C}^{42}$ for some $A$, $C\in\GL_2(\Z)$ of orders $4$ and $2$, respectively.
\end{prop}
\begin{proof}
Let $f\colon B/S\rightarrow \texttt{S(8, 18)}$ be a skew brace isomorphism. Denote $S=\Soc(B)$.  By Lemma~\ref{lemma-C4C2-quo-Z-bas}, there exists a $\Z$-basis $\{a,b\}$ of $(B,+)$ such that $f(a+S)\in \{(1+4\Z,0+2\Z),(1+4\Z,1+2\Z)\}$ and $f(b+S)=(0+4\Z,1+2\Z)$. Denote $\bar a =a+S$ and $\bar b=b+S$. By Equation~\eqref{eq-S8-18}, we have that 
\begin{align*}
0&=1, & 2\bar a&=\bar a^2\bar b, & \bar b&= \bar b, & 2\bar a +\bar b&= \bar a^2,\\
\bar a&=\bar a,& 3\bar a&=\bar a^3\bar b, & \bar a +\bar b&= \bar a^3, & 3\bar a +\bar b&= \bar a\bar b.
\end{align*}
Hence, $(B/S,\cdot)=\langle \bar a,\bar b\rangle_\bullet$ and $\lambda_b\circ \lambda_a\circ \lambda_b=\lambda_a^{-1}$.

Let us define $m_1\colon \Z\oplus\Z\rightarrow\Z_4$ and $m_2\colon \Z\oplus\Z\rightarrow\Z_2$ given by
\[m_1(\alpha,\beta)=(-1)^\beta\alpha+4\Z,\quad m_2(\alpha,\beta)=\frac{(\alpha-1)(\alpha-2\beta)}{2}+2\Z.\]
It is easy to check that
\[\alpha_0\bar a+\beta_0\bar b=\bar a^{m_1(\alpha_0,\beta_0)}\bar b^{m_2(\alpha_0,\beta_0)},\quad 0\leq \alpha_0\leq 3,\;0\leq\beta_0 \leq 1.\]
Let $x=\alpha a+\beta b\in B$ and consider $\alpha_0\in\{0,1,2,3\}$, $\beta_0\in\{0,1\}$ such that $\alpha=4k+\alpha_0$, $\beta=2l+\beta_0$ for some $k$, $l\in \Z$. By Lemma~\ref{lemma-S18-m},
\[x+S=\alpha_0 \bar a+\beta_0 \bar b=\bar a^{m_1(\alpha_0,\beta_0)}\bar b^{m_2(\alpha_0,\beta_0)}=a^{m_1(\alpha,\beta)}b^{m_2(\alpha,\beta)}+S.\]
We have that
\[\lambda_x=\lambda_a^{m_1(\alpha,\beta)}\circ\lambda_b^{m_2(\alpha,\beta)}\text{ for all }x=\alpha a+\beta b\in B.\]

Consider the group isomorphism of $\Z\oplus\Z$ given by $\alpha a+\beta b\mapsto (\alpha,\beta)$. It induces a skew brace structure in $\Z\oplus\Z$, which is isomorphic to $B$, given by $x\cdot y=x+A^{m_1(x)}C^{m_2(x)}y$ where $A$ and $C$ are the matrices of $\GL_2(\Z)$ of orders $4$ and $2$, respectively, such that $\lambda_{a}=A$ and $\lambda_b=C$ in the $\Z$-basis $\{(1,0),(0,1)\}$. Note that $CAC=-A$. Therefore, $B^{42}_{A,C}$ is a skew brace isomorphic to $B$.%
\end{proof}

\begin{prop}
All skew braces of the form $B_{A,C}^{42}$ are isomorphic.
\end{prop}
\begin{proof}
  For $k=1,2$ let $A_k,C_k\in \GL_2(\Z)$ of order $4$ and $2$, respectively, such that $B_{A_k,C_k}^{42}$ is a skew brace. By Proposition~\ref{prop-conj-class-elm-ord-4-2}, there exists $P=(p_{ij})\in\GL_2(\Z)$ such that $PA_1P^{-1}=A_2$, $PC_1P^{-1}=C_2$, $p_{11}\equiv 1\pmod 4$, $p_{12}\equiv 0 \pmod 4$, $p_{21}$ is even and $p_{22}$ is odd. By Lemma~\ref{lemma-S18-m}, we have that for all $x\in \Z\oplus\Z$ and $k=1$, $2$,
\[m_k(Px)=m_k(p_{11}x_1+p_{12}x_2,p_{21}x_1+p_{22}x_2)=m_k(x_1,x_2)=m_k(x).\]
Therefore,
\begin{align*}
P(x+A_1^{m_1(x)}C_1^{m_2(x)}y)&=Px+(PA_1P^{-1})^{m_1(x)}(PC_1P^{-1})^{m_2(x)}(Py)\\&=Px+A_2^{m_1(Px)}C_2^{m_2(Px)}(Py).
\end{align*}
Hence, $P$ is a skew brace isomorphism from $B_{A_1,C_1}^{42}$ to $B_{A_2,C_2}^{42}$.%
\end{proof}

\begin{ex}
In particular, we can consider 

\[A=\begin{bmatrix}
1 & -2\\ 1 & -1
\end{bmatrix},\quad C=\begin{bmatrix}
-1 & 0\\ -1 & 1
\end{bmatrix}.\]
\end{ex}

\section{Multiplicative groups}\label{sec-mult-grps}

The classification obtained in the previous sections is intrinsic to the brace structure and does not rely on the classification of wallpaper groups. We now use crystallographic terminology only to identify the abstract isomorphism type of each multiplicative group. This requires two pieces of information: the integral conjugacy class of the point-group action on the translation lattice $\operatorname{Soc}(B)$, and, in the cases where a point group admits more than one crystallographic extension, whether the relevant cosets contain genuine reflections or only glide reflections.

A group $\Gamma$ is a \emph{wallpaper group} if there is an exact sequence of groups
\[1\longrightarrow\Z\times\Z\longrightarrow \Gamma\longrightarrow P\longrightarrow 1\]
where $P$ is a finite subgroup of $\GL_2(\Z)$. In that case $P$ is called the \emph{point group} of $\Gamma$. There are exactly $17$ of these groups (see \cite[Chapter~26]{ArmstrongGroupsSymmetry88} or \cite[Chapter~5]{MorandiWallpaper2003}).

By \cite[Proposition~4]{Rump24-jalg}, if $B$ is a skew brace with free abelian additive group of rank two and finite index, then $(B,\cdot)$ is a wallpaper group and $(B/\Soc(B),\cdot)$ is its point group. We can easily compute the conjugacy class of the point groups for the $16$ braces of Theorem~\ref{teo-A}. The distinction between the $p$ and the $c$ cases in the point groups of type $\mathbf{D}_1$ or $\mathbf{D}_2$ is based on the following result.
\begin{lemma}
  Let $T\cong\operatorname{Z}^2$ be the translation lattice of a wallpaper group and let $P\le \operatorname{GL}(T)$ be a point group of type $\mathbf{D}_1$ or $\mathbf{D}_2$. For $i\in\{1,2\}$, $P$ belongs to the primitive class $\mathbf{D}_{i,p}$ if and only if every element of~$P$ is congruent to~$I$ modulo~$2$. Otherwise, $P$ belongs to the centred class $\mathbf{D}_{i,c}$.
\end{lemma}
\begin{proof}
  For $i=1$, the primitive and centred classes are represented by
  \[\left\langle \begin{bmatrix}1&0\\0&-1\end{bmatrix}\right\rangle\quad\text{and}\quad\left\langle\begin{bmatrix}0&1\\1&0\end{bmatrix}\right\rangle,\]
  respectively. For $i=2$, one adjoins the central element $-I$ to these representatives. Modulo~$2$, both $-I$ and the diagonal reflection reduce to $I$, whereas the interchange reflection does not. Since reduction modulo~$2$ preserves conjugacy in~$\operatorname{GL}_2(\mathbb{Z})$, the result follows from Proposition~\ref{prop-finite-conj-class-subgrps-gl2Z}.
\end{proof}
The results appear in Table~\ref{tab-point-groups}.
\begin{table}[tb]
  \centering
  \caption{Point and wallpaper groups associated with the skew braces whose additive group is free abelian of rank two}
  \label{tab-point-groups}\label{tab-wall}
  \renewcommand\arraystretch{1.2}
  \begin{tabular}{rccccc}
    $B$&$(\Soc(B),{+})$&$\operatorname{Im}\lambda$&$\operatorname{Im}\lambda$&Conj.&$(B,{\cdot})$\\[-1mm]
    &&(canonical basis)&(lattice basis)&class&\\\hline
    1. &$\mathbb{Z}\oplus\mathbb{Z}$&$\{I\}$&$\{I\}$&$\mathbf{C}_1$&$\mathsf{p1}$\\\hline
    2. &$2\mathbb{Z}\oplus\mathbb{Z}$&$\langle -I\rangle$&$\langle -I\rangle$& $\mathbf{C}_2$&$\mathsf{p2}$\\\hline
    3. &$2\mathbb{Z}\oplus\mathbb{Z}$&$\left\langle \left[\begin{smallmatrix}1&0\\0&-1\end{smallmatrix}\right]\right\rangle$&$\left\langle \left[\begin{smallmatrix}1&0\\0&-1\end{smallmatrix}\right]\right\rangle$&$\mathbf{D}_{1,p}$&$\mathsf{pg}$\\\hline
    4. &$2\mathbb{Z}\oplus\mathbb{Z}$&$\left\langle \left[\begin{smallmatrix}-1&0\\0&1\end{smallmatrix}\right]\right\rangle$&$\left\langle \left[\begin{smallmatrix}-1&0\\0&1\end{smallmatrix}\right]\right\rangle$&$\mathbf{D}_{1,p}$&$\mathsf{pm}$\\\hline
    5. &$2\mathbb{Z}\oplus\mathbb{Z}$&$\left\langle \left[\begin{smallmatrix}1&2\\0&-1\end{smallmatrix}\right]\right\rangle$&$\left\langle \left[\begin{smallmatrix}1&1\\0&-1\end{smallmatrix}\right]\right\rangle$&$\mathbf{D}_{1,c}$&$\mathsf{cm}$\\\hline
    6. &$2\mathbb{Z}\oplus\mathbb{Z}$&$\left\langle \left[\begin{smallmatrix}1&0\\1&-1\end{smallmatrix}\right]\right\rangle$&$\left\langle \left[\begin{smallmatrix}1&0\\2&-1\end{smallmatrix}\right]\right\rangle$&$\mathbf{D}_{1,p}$&$\mathsf{pg}$\\\hline
    7. &$3\mathbb{Z}\oplus\mathbb{Z}$&$\left\langle \left[\begin{smallmatrix}1&-3\\1&-2\end{smallmatrix}\right]\right\rangle$&$\left\langle \left[\begin{smallmatrix}1&-1\\3&-2\end{smallmatrix}\right]\right\rangle$&$\mathbf{C}_3$&$\mathsf{p3}$\\\hline
    8. &$2\mathbb{Z}\oplus 2\mathbb{Z}$&$\left\langle \left[\begin{smallmatrix}1&-2\\1&-1\end{smallmatrix}\right]\right\rangle$&$\left\langle \left[\begin{smallmatrix}1&-2\\1&-1\end{smallmatrix}\right]\right\rangle$&$\mathbf{C}_4$&$\mathsf{p4}$\\\hline
    9. &$2\mathbb{Z}\oplus 2\mathbb{Z}$&$\left\langle -I, \left[\begin{smallmatrix}1&0\\0&-1\end{smallmatrix}\right]\right\rangle$&$\left\langle -I, \left[\begin{smallmatrix}1&0\\0&-1\end{smallmatrix}\right]\right\rangle$&$\mathbf{D}_{2,p}$&$\mathsf{pmg}$\\\hline
    10. &$2\mathbb{Z}\oplus 2\mathbb{Z}$&$\left\langle -I, \left[\begin{smallmatrix}-1&0\\0&1\end{smallmatrix}\right]\right\rangle$&$\left\langle -I, \left[\begin{smallmatrix}-1&0\\0&1\end{smallmatrix}\right]\right\rangle$&$\mathbf{D}_{2,p}$&$\mathsf{pgg}$\\\hline
    11. &$2\mathbb{Z}\oplus 2\mathbb{Z}$&$\left\langle -I, \left[\begin{smallmatrix}1&0\\-2&-1\end{smallmatrix}\right]\right\rangle$&$\left\langle -I, \left[\begin{smallmatrix}1&0\\-2&-1\end{smallmatrix}\right]\right\rangle$&$\mathbf{D}_{2,p}$&$\mathsf{pmm}$\\\hline
    12. &$2\mathbb{Z}\oplus 2\mathbb{Z}$&$\left\langle -I, \left[\begin{smallmatrix}-1&0\\2&1\end{smallmatrix}\right]\right\rangle$&$\left\langle -I, \left[\begin{smallmatrix}-1&0\\2&1\end{smallmatrix}\right]\right\rangle$&$\mathbf{D}_{2,p}$&$\mathsf{pgg}$\\\hline
    13. &$4\mathbb{Z}\oplus \mathbb{Z}$&$\left\langle -I, \left[\begin{smallmatrix}1&0\\0&-1\end{smallmatrix}\right]\right\rangle$&$\left\langle -I, \left[\begin{smallmatrix}1&0\\0&-1\end{smallmatrix}\right]\right\rangle$&$\mathbf{D}_{2,p}$&$\mathsf{pmg}$\\\hline
    14. &$4\mathbb{Z}\oplus \mathbb{Z}$&$\left\langle -I, \left[\begin{smallmatrix}1&4\\0&-1\end{smallmatrix}\right]\right\rangle$&$\left\langle -I, \left[\begin{smallmatrix}1&1\\0&-1\end{smallmatrix}\right]\right\rangle$&$\mathbf{D}_{2,c}$&$\mathsf{cmm}$\\\hline
    15. &$4\mathbb{Z}\oplus \mathbb{Z}$&$\left\langle -I, \left[\begin{smallmatrix}1&0\\1&-1\end{smallmatrix}\right]\right\rangle$&$\left\langle -I, \left[\begin{smallmatrix}1&0\\4&-1\end{smallmatrix}\right]\right\rangle$&$\mathbf{D}_{2,p}$&$\mathsf{pgg}$\\\hline
    16. &$4\mathbb{Z}\oplus 2\mathbb{Z}$&$\left\langle \left[\begin{smallmatrix}1&-2\\1&-1\end{smallmatrix}\right], \left[\begin{smallmatrix}-1&0\\-1&1\end{smallmatrix}\right]\right\rangle$&$\left\langle \left[\begin{smallmatrix}1&-1\\2&-1\end{smallmatrix}\right], \left[\begin{smallmatrix}-1&0\\-2&1\end{smallmatrix}\right]\right\rangle$&$\mathbf{D}_4$&$\mathsf{p4g}$\\\hline
  \end{tabular}
\end{table}

In \cite[Table~5.1]{MorandiWallpaper2003}, we can see that some point groups only have one possible wallpaper group associated with them. With this we can determine the multiplicative group of the skew braces 1.~($\mathsf{p1}$), 2.~($\mathsf{p2}$), 5.~($\mathsf{cm}$), 7.~($\mathsf{p3}$), 8.~($\mathsf{p4}$), and 14.~($\mathsf{cmm}$).

The point group $\mathbf{D}_{1,p}$ gives rise to two wallpaper groups: the split extension $\mathsf{pm}$ and the non-split extension $\mathsf{pg}$. Equivalently, $\mathsf{pm}$ contains a genuine reflection lifting the non-trivial point-group element, whereas $\mathsf{pg}$ contains only glide reflections. Hence, to classify the multiplicative groups of 3., 4., and 6., we only need to see whether there exists a subgroup of $(B,\cdot)$ of order $2$, consisting of pure reflections, not contained in $\Soc(B)=2\Z\oplus\Z$. If this subgroup exists, the group is $\mathsf{pm}$, otherwise, it is $\mathsf{pg}$.

Let $x\in B$ and suppose that $\lambda_x$ is a reflection. Since $x^2=x+\lambda_x(x)$, the affine isometry represented by $x$ is a genuine reflection if and only if $(I+\lambda_x)x=0$. Otherwise, it is a glide reflection.
\begin{enumerate}
  \setcounter{enumi}{2}
 \item Consider $g=(2m+1, n)$ with $m$, $n\in\Z$, then $g\cdot g=(4m+2,0)$, which cannot be $(0,0)$. As $(1,0)\cdot (1,0)=(2,0)$, we have that $(1,0)$ acts as a glide reflection and the group is isomorphic to $\mathsf{pg}$.
 \item In this case $(1,0)$ has order $2$, hence, it acts as a pure reflection and $(B,\cdot)$ is isomorphic to $\mathsf{pm}$.
   \addtocounter{enumi}{1}
 \item In this case, for an element $(2m+1,n)$ outside $\Soc(B)$, we have that $(2m+1,n)\cdot(2m+1,n)=(4m+2,2m+1)\ne (0,0)$ and so it cannot act as a pure reflection. Consequently, $(B, {\cdot})$ is isomorphic to $\mathsf{pg}$. Note that $(1,0)\cdot (1,0)=(2,1)$, the eigenvector for the eigenvalue~$1$ of $\left[\begin{smallmatrix}1&0\\1&-1\end{smallmatrix}\right]=\lambda_{(1,0)}$.
\end{enumerate}

For the skew braces 9., 10., 11., and 12., note that $S=\Soc(B)=2\Z\oplus 2\Z$ and 
\[(B/S,\cdot)=\{S,(1,0)+S,(0,1)+S,(1,1)+S\}.\]
In all four cases, the coset $S$ acts trivially on $S$ and the coset $(1,0)+S$ acts by $-I$ on $S$. Hence, the remaining two cosets are the ones that act via reflections.

\begin{enumerate}
\setcounter{enumi}{8}
\item   We have that $(0,1)^2=0$, that is, $(0,1)$ is a pure reflection, and for all $x=(2m+1,2n+1)\in (1,1)+S$, $x^2=(0,4n+2)\in S\setminus\{(0,0)\}$, in other words, $x$ induces a glide reflection. Therefore, $(B,\cdot)$ contains reflections and glide reflections and so it is isomorphic to $\mathsf{pmg}$.

\item We have that for all $x=(2m,2n+1)\in (0,1)+S$, $x^2=(0,4m+2)\in S\setminus\{(0,0)\}$ and the same happens with $y=(2m+1,2n+1)\in (1,1)+S$, $y^2=(4m+2,0)\in S\setminus\{(0,0)\}$. Therefore, $(B,\cdot)$ contains only glide reflections and so it is isomorphic to $\mathsf{pgg}$.

\item We have that $\lambda_{(0,1)}=\left[\begin{smallmatrix}1&0\\-2&-1\end{smallmatrix}\right]$ and $\lambda_{(1,-1)}=\left[\begin{smallmatrix}-1&0\\2&1\end{smallmatrix}\right]$ correspond to reflections and $(0,1)^2=(1,-1)^2=0$, so $(0,1)$ and $(1,-1)$ correspond to pure reflections. Therefore, $(B,\cdot)$ is isomorphic to $\mathsf{pmm}$.

\item We have that for all $x=(2m,2n+1)\in (0,1)+S$, $x^2=(0,4m+4n+2)\in S\setminus\{(0,0)\}$ and the same happens with  $y=(2m+1,2n+1)\in(1,1)+S$, $y^2=(4m+2,-4m-2)\in S\setminus\{(0,0)\}$. Therefore, $(B,\cdot)$ contains only glide reflections and so it is isomorphic to $\mathsf{pgg}$.
\end{enumerate}

For the skew braces 13., 14.,\ and 15., note that $S=\Soc(B)=4\Z\oplus \Z$ and 
\[(B/S,\cdot)=\{S,(1,0)+S,(2,0)+S,(3,0)+S\}.\]
In the case 14., the conjugacy class of the point group is $\mathbf{D}_{2,c}$, therefore we are left only with the cases 13.\ and~15, in which we must distinguish between both extensions of $\mathbf{D}_{2,p}$.
In all three cases, the coset $S$ acts trivially on $S$ and the coset $(1,0)+S$ acts by $-I$ on $S$. Hence, the remaining two cosets are the ones that act via reflections.

\begin{enumerate}
\setcounter{enumi}{12}
\item We have that $(3,0)^2=0$ and for all $x=(4m+2,n)\in (2,0)+S$, $x^2=(8m+4,0)\in  {\Soc(B)}\setminus\{(0,0)\}$. Therefore, $(B,\cdot)$ contains pure reflections and glide reflections and so it is isomorphic to $\mathsf{pmg}$.
\addtocounter{enumi}{1}
\item For all $x=(4m+2,n)\in (2,0)+S$, $x^2=(8m+4,4m+2)\in S\setminus\{(0,0)\}$, and for all $y=(4m+3,n)\in (3,0)+S$, $y^2=(0, -4m+2n-3)\in S\setminus\{(0,0)\}$. Therefore $(B, {\cdot})$ does not contain pure reflections and so it is isomorphic to $\mathsf{pgg}$.
\end{enumerate}

Finally, for the skew brace 16., we see that $S=4\mathbb{Z}\oplus 2\mathbb{Z}$ and for the classes $(0,1)+S$, $(2,0)+S$, $(3,0)+S$, $(3,1)+S$, the respective matrices of the lambda maps are $C$, $A^2C$, $A^3C$, and $AC$. The four reflections of $\mathbf{D}_4$ split into the two conjugacy classes $\{C, A^2C\}$ and $\{AC, A^3C\}$. For $x=(4m,2n+1)\in (0,1)+S$, we have that $x^2=(0,-4m+4n+2)\in S\setminus\{(0,0)\}$. Thus, $x$ acts as a glide reflection. Hence, the coset corresponding to $C$ contains no elements of order~$2$, so this reflection class lifts only to glide reflections. Therefore the group cannot be $\mathsf{p4m}$; since $\mathbf{D}_4$ admits only the two wallpaper groups $\mathsf{p4m}$ and $\mathsf{p4g}$, it follows that $(B, {\cdot})$ is isomorphic to $\mathsf{p4g}$. An alternative argument appears in \cite[Section~6]{Rump24-jalg}.

As a conclusion, we summarise in Table~\ref{tab-wall} the isomorphism types of the multiplicative groups of the skew  braces whose additive group is free abelian of rank two.

\section{Conclusion}
We have obtained a complete and explicit classification of cofinite skew braces with additive group $\mathbb{Z}^2$. The classification contains $16$ isomorphism classes, whose multiplicative groups realise twelve wallpaper groups. The argument shows that, in rank two, the brace structure is governed by the arithmetic of finite-order matrices in $\operatorname{GL}_2(\mathbb{Z})$, together with the congruence restrictions imposed by the socle quotient.

The resulting description complements the general cohomological and computational framework of~\cite{LutowskiSzczepanskiZamojskaDzienio26-arXiv-cofin-int-braces-crystallographic-gps}. Whereas that framework is designed for uniform enumeration in higher dimensions, the present treatment exposes the low-dimensional mechanism directly: cyclic, elementary abelian and dihedral images of the lambda map lead to the three branches of the classification, and the resulting crystallographic groups are distinguished by elementary lattice and lifting criteria.

\section*{Acknowledgements}
This work is supported by the grant PID2024-159495NB-I00, funded by MICIU/AEI/10.13039/501100011033 and by ERDF/EU, and by the grant CIAICO/2023/007 from the Conselleria d’Educació, Cultura, Universitats i Ocupació of the Generalitat Valenciana. The fourth author is funded by the Spanish Ministry of Science, Innovation and Universities through an FPU predoctoral grant FPU24/01319. The third author is grateful to the Universitat de València for their support to host researchers affected by the war in Ukraine.

The authors are grateful to Antonio Viruel for a valuable comment following the presentation of a preliminary version of this work on 5 June 2026 at the \emph{XXII Non-Associative Day in Madrid}. His observation prompted the authors to identify explicitly the multiplicative groups of the sixteen braces with the corresponding wallpaper groups.

\section*{Data availability statement}
No datasets have been generated during the preparation of this manuscript.
\bibliographystyle{plain}
\bibliography{bibgroup}

\end{document}